\documentclass[11pt, a4paper]{article}

\usepackage[T1]{fontenc}
\usepackage[utf8]{inputenc}
\usepackage{lmodern}
\usepackage{microtype}

\usepackage[left=2.56cm, right=2.56cm, top=2.25cm, bottom=3.25cm]{geometry}
\usepackage{amsmath}
\usepackage{amssymb}
\usepackage{amsthm}
\usepackage{mathtools}
\usepackage{bbm}
\usepackage{enumerate}
\usepackage{enumitem}
\usepackage[dvipsnames]{xcolor}

\usepackage{multirow}
\usepackage{booktabs}
\usepackage{empheq}
\usepackage{color}
\usepackage[%
    font={small,sf},
    labelfont=bf,
    format=hang,    
    format=plain,
    margin=0pt,
    width=0.8\textwidth,
]{caption}
\usepackage{subcaption}
\usepackage{placeins}
\usepackage[square,comma,numbers]{natbib}
\usepackage{hyperref}
\usepackage{graphicx} %

\usepackage{tikz}
\usetikzlibrary{babel}

\numberwithin{equation}{section}
\usepackage{environ}
\makeatletter
\newsavebox{\measure@tikzpicture}
\NewEnviron{scaletikzpicturetowidth}[1]{%
  \def\tikz@width{#1}%
  \begin{lrbox}{\measure@tikzpicture}%
  \BODY
  \end{lrbox}%
  \pgfmathparse{#1/\wd\measure@tikzpicture}%
  \BODY
}
\makeatother

\usepackage[dvipsnames]{xcolor}
\usepackage{soul}

\newcommand*\indic[1]{\mathbbm{1}_{\{ #1 \}}}

\def\cF{{\mathcal F}}
\def\cG{{\mathcal G}}

\def\cL{{\mathcal L}}
\def\cM{{\mathcal M}}

\def\cP{{\mathcal P}}

\def\cU{{\mathcal U}}

\def\cQ{{\mathcal Q}}

\def\cW{{\mathcal W}}

\def\E{\mathbb{E}}

\def\N{\mathbb{N}}

\def\P{\mathbb{P}}
\def\R{\mathbb{R}}

\def\d{\mathrm{d}}

\def\Lip{{\textstyle Lip}}

\providecommand{\abs}[1]{\lvert#1\rvert}
\providecommand{\norm}[1]{\lVert#1\rVert}

\usepackage{MnSymbol}
\theoremstyle{plain}
\newtheorem{theorem}{Theorem}[section]
\newtheorem{lemma}[theorem]{Lemma}
\newtheorem{corollary}[theorem]{Corollary}
\newtheorem{proposition}[theorem]{Proposition}
\newtheorem{assumption}[theorem]{Assumption}
\newtheorem{definition}[theorem]{Definition}
\newtheorem{example}[theorem]{Example}
\newtheorem{remark}[theorem]{Remark}

\hypersetup{hidelinks,
 pdftitle={Bayesian inference for partially observed PDMPs},
 pdfauthor={Romain Hu and Quentin Cormier}}
\usepackage[symbol]{footmisc}

\title{Bayesian inference for partially observed PDMPs}
\author{Quentin Cormier\thanks{Corresponding author. Inria Saclay, CMAP,
  Ecole Polytechnique, IP Paris, France.\newline
  Email: \href{mailto:quentin.cormier@inria.fr}{\texttt{quentin.cormier@inria.fr}}}
  \and Romain H\^u\thanks{Email: \href{mailto:romainhu@laposte.net}{\texttt{romainhu@laposte.net}}}}
\date{\today}
\begin{document}
\maketitle
\begin{abstract}
We propose and analyze a particle system algorithm for estimating
the parameters driving a piecewise-deterministic Markov process (PDMP). Our
motivation comes from the problem of estimating the synaptic weights of a
neuronal network using only the observed spike train of each neuron. For each
candidate synaptic weight matrix, the PDMP dynamics and the observed spikes
determine the membrane potential trajectory of each neuron.
Working in a Bayesian setting, we show that the posterior distribution admits a
probabilistic representation using a McKean--Vlasov equation. This leads us to
study a natural particle system associated with this equation. We
prove that the empirical measure of the particle system converges to the true
posterior as the number of particles grows. Under a natural identifiability
condition, we also prove almost sure posterior consistency as the
observation time grows to infinity.
Together, these results support the use of the particle algorithm to estimate
the unknown parameters.


\end{abstract}
\vspace{5pt}
\setcounter{tocdepth}{2}
\section{Introduction}
\label{sec:introduction}
The main motivation of this work is to infer the synaptic connectivity of
a neuronal network from its spike trains, while quantifying uncertainty
about the inferred connections. We consider a network of $p$ neurons whose
membrane potentials evolve deterministically between spikes. When neuron
$j$ spikes, its potential is reset to zero and the potential of each other
neuron $i$ receives an increment $w_{ji}$. The unknown weights therefore
determine how past spikes influence future firing. The following
piecewise-deterministic Markov process (PDMP) is our motivating example.
\begin{definition}[Neuron network PDMP]\label{def:neurons}
For $i \in \{1,\ldots,p\}$, let $(N^i_t)$ count the spikes of neuron $i$, with
predictable intensity $(\lambda_t^i(w))$, and set
\begin{equation}\label{eq:neurons}
\begin{split}
	V_t^i(w) =& \ v_0^i(w)-a\int_0^t V_s^i(w)\d s
 + \sum_{j \neq i}\int_0^t w_{ji} \d N_s^j\\
 &-\int_0^t V_{s-}^i(w) \d N_s^i,
 \qquad \lambda_t^i(w) = f(V_{t-}^i(w)).
\end{split}
\end{equation}
Here $w_{ji}$ is the weight of the directed connection $j\to i$ (there
are no self-connections), $a\geq0$ is the decay rate, $v_0$ is a known
Lipschitz function of the parameter, and $f: \R \rightarrow \R_+$ is the firing-rate
function. When the weights are the only unknowns, the parameter dimension
is $d=p(p-1)$.
\end{definition}
This neuronal model with random firing and reset was
introduced by \cite{eva1}. Here the network size is fixed and the
connectivity is unknown. We observe the spike times and neuron labels of
all neurons in the model, but not their membrane potentials. Thus the
information available at time $t$ is
\[
 \cF^N_t=\sigma\{N_s^i:0\leq s\leq t,\ 1\leq i\leq p\}.
\]
We adopt a Bayesian formulation: the unknown parameter $W$ has a known
prior distribution $p_0$, and the object of interest is the evolving
posterior distribution:
\[
 p_t = \cL(W \mid \cF^N_t).
\]
For example, independent Bernoulli$(\theta)$ weights, with
$\theta\in(0,1)$, describe a binary random connectivity matrix. The
posterior then gives connection probabilities
$\P(W_{ji}=1 \mid \cF^N_t)$ as well as joint probabilities and dependencies
between connections. The framework also allows for continuous weights and more
sophisticated priors.

This observation scheme is motivated by extracellular recordings with
microelectrode arrays (MEAs). High-density MEAs combine dense spatial
sampling with the ability to record and electrically stimulate neuronal
populations \cite{ballini2014}. After spike detection and sorting, such
recordings provide neuron-labelled spike trains rather than direct
measurements of the membrane potentials in~\eqref{eq:neurons}. A posterior
over connectivity can provide a baseline description of a recorded
network, distinguish well-supported connections from uncertain ones, and
inform subsequent stimulation experiments.

The principal computational difficulty is the size of the parameter
space. A binary network without self-connections has $2^{p(p-1)}$
possible connectivity matrices. Even though the point-process likelihood
is explicit (Proposition~\ref{prop:posterior}), computing posterior
expectations can be costly. Our aim is to track the posterior online as
spikes are recorded. In closed-loop MEA systems, for example, the recorded
activity guides subsequent stimulation \citep{muller2013}.
In \cite{BaradelCormier}, a similar Bayesian approach is
used in a stochastic control problem, where the
posterior of an unknown intensity parameter is updated from the observed
jump times and used to make control decisions.

For any candidate set of weights $w$, the recorded spike trains determine
the membrane potential trajectories in~\eqref{eq:neurons}. Starting from
$v_0(w)$, one follows the deterministic decay until the next spike. The
firing neuron's label then indicates which potential to reset and which
synaptic increments to apply. The resulting potentials give the firing
intensities for that candidate weight $w$.

Section~\ref{sec:model} considers a class of parametrized PDMPs, within
the framework introduced by \cite{david1984}, for which the same
reconstruction is possible. We call an occurrence that triggers a jump
update an \emph{event}, and its \emph{type} specifies which update to
apply. In the neuronal example, an event is a spike and its type is the
label of the firing neuron. The unknown parameters can influence the deterministic
flow, the jump updates, the event intensities, and the initial condition.
For each candidate parameter, the observed event times and types suffice
to reconstruct the state trajectory, so the posterior can be approximated
by particles in parameter space.

Our algorithm uses both observed events and periods of silence to
update the posterior.
Between observed events, the particles evolve as a Moran-type system
\citep{moran1958}, with one particle replaced at a time and the population
size held fixed. Each particle is replaced by a copy of a uniformly
chosen member of the population at a rate equal to its total predicted
event intensity. This selects against parameters that predict events
during an observed period of silence. At an event of type $i$, the entire
population is resampled with weights proportional to the intensity each
particle assigns to type $i$.

We identify the posterior as the conditional law of a McKean--Vlasov
jump process, obtained by replacing the empirical resampling distribution
by the process's own law.
By coupling the particles with conditionally independent copies of this
process, we prove a quantitative conditional propagation of chaos result on fixed
time horizons (Theorem~\ref{thm:particle-convergence}). The error bound
depends on the parameter dimension and the observed path. We extend this
result to independent mutation steps that preserve the current posterior
and satisfy a Lipschitz condition (Theorem~\ref{mh:convergence}). In our
experiments on binary networks, Metropolis--Hastings moves allow particles
to recover configurations lost through resampling and reduce the error
in the estimated posterior.

We also give a pathwise criterion for almost sure posterior consistency
as the recording time tends to infinity (Theorem~\ref{con:thm-general-prior}).
It relies on persistent separation of the reconstructed intensities
and requires no ergodicity assumption on the PDMP. In the neuronal model,
if neuron $i$ fires and the next spike comes from neuron $j\ne i$, the
reset of neuron $i$ ensures that its potential just after the second
spike is exactly $w_{ji}$. Such pairs followed by a period of silence
occur with positive frequency and allow us to distinguish any two
different weight matrices. We thus prove that the posterior concentrates
almost surely at the true weights, even when the initial potentials are
unknown, under the assumptions of Proposition~\ref{con:prop-neurons}.
The long-time behaviour of the finite particle system remains open.

Previous approaches to inferring neuronal interactions from spike trains
include maximum likelihood estimation \citep{Chornoboy}, coupled
generalized linear models \citep{pillow2008} and Lasso estimation for
multivariate Hawkes processes \citep{Patricia1}. \citet{Patricia2} combined
adaptive nonparametric estimation with goodness-of-fit tests for Poisson
and Hawkes models. \citet{monasson2011} developed Bayesian procedures for inferring
interactions in stochastic integrate-and-fire networks through
most-likely voltage trajectories and fluctuation corrections. Bayesian
network Hawkes models combine point-process likelihoods with graph priors
\citep{linderman2014}. \citet{sulem2024} established
posterior concentration and graph-selection results for nonlinear Hawkes
processes, and \citet{sulem2025} developed scalable variational Bayesian
methods, including for sigmoid Hawkes models.

For networks in which firing resets a neuron's memory,
\citet{duarte2019} established consistent graph estimation in discrete
time. In continuous time, \citet{desantis2022} exploited the reset
mechanism to detect the presence and sign of an interaction from the
spike trains of just two neurons. Our consistency proof uses a related
spike pattern to identify the individual weights from the full network
recording. \citet{quayle2027} developed a maximum likelihood method for
Hawkes processes with variable length memory.

Continuous-time filters for point-process observations have been used
to estimate hidden states from neural activity \citep{eden2008}.
\citet{surace2020} developed an unweighted feedback particle filter for
such observations. Closer to our setting, \citet{linderman2014plasticity}
used particle Markov chain Monte Carlo to infer time-varying synaptic
weights and plasticity rules from spike trains. Here each particle
represents a candidate set of static parameters, and the population
tracks their joint posterior as the recording proceeds.

From a computational perspective, the construction belongs to the
Feynman--Kac approach to particle approximation. The continuous selection
induced by silence is closely related to the Moran particle systems
studied by \citet{delmoral2000,delmoral2007}. Posterior-preserving mutation follows the
resample--move principle of \citet{gilks2001}, and is related to sequential
particle methods for static parameters \citep{chopin2002} and sequential
Monte Carlo samplers \citep{delmoral2026}. \citet{eberle2013} analysed
continuous-time particle systems combining selection and Markov chain
Monte Carlo moves. Our coupling accounts for both continuous selection
and simultaneous resampling at the observed event times.
The observation scheme also differs from that of \citet{azais2014},
who use observed post-jump states and inter-jump durations for
nonparametric PDMP inference. Finally, the mean-field limit used in our proofs
concerns the algorithmic particle population, whereas the neuronal
mean-field limits in \citet{eva1,eva2} concern an increasing number of
interacting neurons.

Section~\ref{sec:model} introduces the PDMP class and the posterior
dynamics. Section~\ref{sec:algorithm} defines the particle algorithm and
its exploration mechanism, and Section~\ref{sec:results} states the main
results. The consistency and particle-convergence proofs are given in
Sections~\ref{sec:consistency-proof} and~\ref{sec:particle-proof},
respectively. Section~\ref{sec:numerics} presents the implementation and
numerical experiments.

\section{Parametrized PDMPs and the posterior distribution}
\label{sec:model}
\subsection{A class of parametrized PDMPs}
Set dimensions $d,p\in\N$ and a filtered probability space
$(\Omega,\cF,(\cF_t),\P)$.
On this space consider $(\Pi^i)$ a collection of $p$ i.i.d. Poisson measure on
$\R_+ \times \R_+$ with intensity the Lebesgue measure. 
We consider the following class of stochastic
differential equations.
\begin{definition}\label{def:pdmp}
For a parameter $w\in\cW\subset\R^d$, let
\begin{equation}\label{eq:pdmp}
 V_t(w)= v_0(w)+\int_0^t b_s(V_s(w),w)\d s
 +\sum_{i=1}^p\int_0^t \int_{\R_+} \indic{z \leq \lambda^i_{s}(w)}
 F^i_s(V_{s-}(w),w) \Pi^i(\d s, \d z).
\end{equation}
The function $v_0:\cW \to \R^p$ encodes the initial condition. 
The map $b:\R_+\times\R^p\times\cW\to\R^p$
is the drift function, and $(F^i)_{1\leq i\leq p}$ is the collection of jump
update functions.
For each type $i$, the counting process is
\[
 N_t^i=\int_0^t \int_{\R_+} \indic{z \leq \lambda^i_s(w)}
 \Pi^i(\d s,\d z),
\]
with predictable intensity under parameter $w$ given by
\[
 \lambda^i_t(w)=f_i(V_{t-}(w),w).
\]
We denote their respective jump times by $(\tau_k^i)_{k\geq1}$.
The coefficients are assumed to give a unique, non-explosive pathwise solution.
\end{definition}

SDEs in this class represent the evolution of a vector quantity $V$ driven
by $p$ different types of events whose occurrences are marked by the
point processes $(N^i)_{1\leq i\leq p}$. Between such occurrences,
$V$ evolves deterministically according to the ODE defined by the drift
function $b$. When an event of type $i$ occurs at time $\tau_k^i$,
$V_{\tau_k^i}$ jumps according to its current value $V_{\tau_k^i-}$
through the jump update $F^i$. The vector $w$ parametrizes the PDMP at
the level of drift, jump update and intensity, as well as the initial state.

The key assumption of this work is that only the event times and their types are
observed. We write:
\begin{equation}
\label{eq:cFNt}
 \cF_t^N = \sigma\{N_s^i:s\leq t,\ 1\leq i\leq p\},\qquad
 D_t = \{(\tau_k^i,i):\tau_k^i\leq t,\ 1\leq i\leq p\}.
\end{equation}
Given a single record $D_t$, we reconstruct $V_t(w)$ for every candidate
$w$ by solving the drift equation between recorded events and applying
the increment $F^i$ at each recorded event of type $i$. We use
$\lambda_s^i(w)$ for the resulting intensity evaluated at the pre-event
state $V_{s-}(w)$. We assume the reconstructions are jointly measurable
in the parameter and the record, with each intensity predictable in the
observation filtration.

We denote by $\Lambda_t(w)$ the
sum of the intensities:
\[
\Lambda_t(w):=\sum_{i=1}^p\lambda_t^i(w).
\]
\begin{assumption}\label{ass:intensities} Assume that:	\begin{enumerate}
	\item The parameter space $\cW$ is a non-empty compact subspace of $\R^d$.
	\item There are constants $\underline\lambda,\overline\lambda>0$ such that
\begin{equation}\label{eq:intensity-bounds}
 0<\underline\lambda\leq\lambda_t^i(w)\leq\overline\lambda
 \quad\text{for all }w\in\cW,\ t\geq0,\ 1\leq i\leq p.
\end{equation}
\end{enumerate}
\end{assumption}
We denote by $ p_0 \in \cP(\cW)$ the prior distribution.
\begin{remark}\label{rem:random-initialization}
Without loss of generality, in our setting, the initial condition $V_0$ can be
random, unknown, and correlated with the unknown parameter of interest. Indeed, given the joint prior $\mu=\cL(V_0,W)$, regard
$\widetilde W=(V_0,W)$ as the unknown parameter, set
$\widetilde p_0=\mu$ and $\widetilde v_0(u,w)=u$, and let the other coefficients
depend only on $w$. 
\end{remark}

\begin{example}
Consider the model of neurons of Definition~\ref{def:neurons}.
Assume for instance that:
\[
 f(v)=\frac{A}{1+e^{-B v}}+C,\qquad A,B,C>0.
\]
The estimation problem is to recover the synaptic connections $w_{ji}$
from the spike times $(\tau_k^i)$.
Let $\tau_t^i=\max\{\tau_k^i:\tau_k^i\leq t\}$ whenever neuron $i$ has
already spiked. Its potential has the particularly simple form
\begin{equation}\label{eq:neuron-reconstruction}
 V_t^i(w)=\sum_{j\ne i}w_{ji}
       \sum_{\tau_l^j\in(\tau_t^i,t]}e^{-a(t-\tau_l^j)}.
\end{equation}
Before the first spike of neuron $i$, this formula has the additional
term $e^{-at}v_0^i(w)$ and the sum is over $(0,t]$. We shall see that all our
results naturally apply to this model.
\end{example}

\subsection{Explicit posterior and its dynamics}
\label{sec:posterior}
For a distribution $p\in\cP(\cW)$ and a bounded test function $\phi$,
we use the notation
\[
 p[\phi]=\int_{\cW}\phi(w)p(\d w).
\]
We take a Bayesian perspective in this work, and assume that the unknown
parameter $W$  is drawn from a prior distribution $p_0 \in \cP(\cW)$
; that is $W \sim p_0$. We take $W$ independent of the driving
Poisson measures. We consider the posterior distribution to be
$p_t(\d \omega)$, defined such that for any bounded measurable test function
$\varphi$,
\[ p_t[\varphi] = \E[\varphi(W) ~|~  \cF^N_t]. \]
An exact explicit formula is available for $p_t$. Let:
\begin{equation}\label{eq:likelihood}
\begin{split}
 L_t(w)
 &=\exp\left\{\sum_{i=1}^p\int_0^t\log\lambda_s^i(w)\d N_s^i
                    -\int_0^t\Lambda_s(w)\d s\right\}\\
 &= \left[ \prod_{i=1}^p\prod_{\tau_k^i\leq t}\lambda_{\tau_k^i}^i(w) \right]
                    \exp\left\{-\int_0^t\Lambda_s(w)\d s\right\}.
\end{split}
\end{equation}
The intensities here are evaluated just before a jump, as in
Definition~\ref{def:pdmp}. Then we have: 
\begin{proposition}\label{prop:posterior}
The posterior distribution given the observed events up to time $t$ is a.s.
\begin{equation}\label{eq:posterior}
 p_t(\d w)= \frac{L_t(w)p_0(\d w)}{\int_{\cW}L_t(w')p_0(\d w')}.
\end{equation}
\end{proposition}
\begin{proof}
	This follows from Girsanov's theorem for point processes, see \cite[L5. Lemma p. 171]{BP}.
\end{proof}
Note that $L_t$ does not depend on the specific equation that
produces the intensities $\lambda_t^i$. A likely parameter generates low intensity
when no event occurs and high intensity at the observed event times.
Because $L_t$ behaves as a piecewise deterministic function with random
jump updates, we obtain an equation for $p_t$ by separating continuous
evolution between consecutive jump times and the jump updates.
\begin{proposition}\label{prop:posterior-dynamics}
Between two consecutive observed jumps, the posterior satisfies, for almost every $t$,
\begin{equation}\label{eq:posterior-flow}
 \frac{\d}{\d t}p_t[\phi]
   =p_t[\Lambda_t]p_t[\phi]-p_t[\phi\Lambda_t].
\end{equation}
At a jump time $\tau_k^i$, it updates according to:
\begin{equation}\label{eq:posterior-jump}
 p_{\tau_k^i}=r_{\tau_k^i}^i(p_{\tau_k^i-}),\qquad
 r_t^i(p)[\phi]:=\frac{p[\phi\lambda_t^i]}{p[\lambda_t^i]}.
\end{equation}
Consequently, $(p_t)$ solve the following Kushner equation:
\begin{equation}\label{eq:posterior-dual}
\begin{split}
 p_t[\phi]={}&p_0[\phi]
 +\int_0^t (p_s[\Lambda_s]p_s[\phi]-p_s[\phi\Lambda_s] )\d s\\
 &+\sum_{i=1}^p\int_0^t
 \left(\frac{p_{s-}[\phi\lambda_s^i]}{p_{s-}[\lambda_s^i]}
              -p_{s-}[\phi]\right)\d N_s^i.
\end{split}
\end{equation}
\end{proposition}
\begin{proof}
Between consecutive jump times,
$\dot L_t(w)=-\Lambda_t(w)L_t(w)$. Differentiating the numerator and
denominator in~\eqref{eq:posterior} gives
\[
 \dot p_t(\d w)=\left( p_t[\Lambda_t]- \Lambda_t(w) \right) p_t(\d w).
\]
Integrating against $\phi$ gives~\eqref{eq:posterior-flow}.
At a jump of type $i$, the likelihood is multiplied by
$\lambda_{\tau_k^i}^i(w)$, which gives~\eqref{eq:posterior-jump}.
Combining these two equations proves~\eqref{eq:posterior-dual}.
\end{proof}
The continuous and jump terms in~\eqref{eq:posterior-dual} each correspond
to a resampling rule for a single particle. 

A key observation is that
the posterior $p_t$ admits the following probabilistic interpretation: $p_t$ is equal to the
marginal of the following Mckean-Vlasov equation, conditional on the observations up to time $t$. 
Fix $T>0$. Conditionally on $\cF_T^N$, let $\bar w_0\sim p_0$, let $\Pi$
be a Poisson random measure on $(0,T]\times\R_+\times\cW$ with intensity
$\d s\,\d z\,p_{s-}(\d u)$, and let
\[
 Q=\sum_{(\tau,i)\in D_T}\delta_{(\tau,U_\tau)},\qquad
 U_\tau\sim r_\tau^i(p_{\tau-})\quad\text{for }(\tau,i)\in D_T,
\]
be the marked point process of observed events. Take $\bar w_0$, $\Pi$
and all the marks to be conditionally independent given $\cF_T^N$.
Then the process defined by the McKean--Vlasov equation
\[
 \begin{aligned}
 \bar w_t={}&\bar w_0+
 \int_{(0,t]\times\R_+\times\cW}
 \indic{z\le\Lambda_s(\bar w_{s-})}(u-\bar w_{s-})\,\Pi(\d s,\d z,\d u)\\
 &+\int_{(0,t]\times\cW}(u-\bar w_{s-})\,Q(\d s,\d u)
 \end{aligned}
\]
satisfies $\operatorname{Law}(\bar w_t\mid\cF_t^N)=p_t$ for every $0\le t\le T$.
We give a precise construction and prove this identity in
Section~\ref{sec:particle-proof} (Proposition~\ref{prop:meanfield}).

During a period of silence, a particle at $w$ is replaced at rate
$\Lambda_s(w)$ by a draw from $p_{s-}$. Thus parameters that predict
frequent events are discarded more quickly. When an event of type $i$ is
observed at time $s$, the particle is resampled from $p_{s-}$ with weights proportional to
$\lambda_s^i$, favoring parameters that predicted this event.
Both rules depend on the particle's own conditional law, which makes the
equation of McKean--Vlasov type. Since sampling from $p_{s-}$ can be
costly in high dimension, we replace it in both rules by the empirical
measure of $L$ particles. This gives the following algorithm.
\section{The particle algorithm}\label{sec:algorithm}
\subsection{The particle system}\label{sec:particle-algorithm}
Let $L \geq 1$. We introduce the following particle system
$w^1_t,\ldots,w^L_t\in\cW$, designed so its empirical measure
\[
 p^L_t:=\frac1L\sum_{l=1}^L\delta_{w^l_t}
\]
approximates and tracks the Bayesian posterior $p_t$ through time.
\begin{samepage}
\begin{definition}[PDMP particle system]
\label{def:particle-system}
The particle system is defined by the following algorithm.
\begin{enumerate}[leftmargin=*,itemsep=2pt]
\item \emph{Initialization:} the initial particles $(w^1_0,\ldots,w^L_0)$ are
drawn according to the prior distribution $p_0^{\otimes L}$.
\item \emph{Between observed jumps:} each particle $w^l$ is replaced, at rate
$\Lambda_t(w^l_{t-})$, by a randomly chosen particle $w^J_{t-}$, where $J$ is
uniform on $\{1,\ldots,L\}$. The particles have independent driving Poisson
measures and independent choices of $J$.
\item \emph{At observed jumps:} when an event $\tau^i_k$ is observed,
each particle is resampled, conditionally independently given the configuration
just before the event, according to
\[
 r^i_{\tau^i_k}(p^L_{\tau^i_k-})
 =\sum_{l=1}^L
 \frac{\lambda^i_{\tau^i_k}(w^l_{\tau^i_k-})}
 {\sum_{l'=1}^L\lambda^i_{\tau^i_k}(w^{l'}_{\tau^i_k-})}
 \delta_{w^l_{\tau^i_k-}}.
\]
\end{enumerate}
\end{definition}
\end{samepage}

The particles are exchangeable: for any permutation $\sigma$ of
$\{1,\ldots,L\}$, the distribution of
$(w^{\sigma(1)}_t,\ldots,w^{\sigma(L)}_t)$ equals that of
$(w^1_t,\ldots,w^L_t)$. The above particle system exhibits the same kind of
behavior as the posterior $p_t$. Indeed, between two consecutive events, particles
that produce high intensities die with intensity $\Lambda_t(w^l_t)$.
When an event of type $i$ occurs, particles concentrate on those that give
high intensity to event $i$.

Our main result is the convergence of the empirical measure $p^L_t$ towards the
posterior $p_t$.
This algorithm can be implemented effectively. However, in large dimension, it
would benefit from a mutation mechanism. We therefore study a variation in
which particles are allowed to mutate.
\subsection{Posterior-invariant exploration}\label{mh:algorithm}
To describe the exploration mechanism, we introduce a Markov kernel
$(s,w)\mapsto K_s(w,\cdot)$ on $\cW$, jointly Borel in time and state and that
satisfy:
\begin{align}
	\label{mh:kernel-assumptions}
 & p_s K_s=p_s \qquad\text{for every }s\in[0,T], \\
 & (p_sK_s)(A) := \int_\cW K_s(w,A)\,p_s(\d w) \nonumber
 \qquad \text{ for all } A \subseteq \cW \text{ Borel}.
\end{align}
The kernel may depend on the observations available at time $s$, that is
$K_s(w, \cdot)$ is $\cF^N_s$-measurable; but does not depend on the particle configuration.
Each particle has an independent exploration clock of rate $R>0$,
independent of all other driving randomness. When its clock ring at time $s$,
the particle at $w$ is replaced by a draw from $K_s(w,\cdot)$.
All the other mechanisms of Definition~\ref{def:particle-system} remain unchanged. 
The kernel used by the algorithm preserves the posterior
distribution: Metropolis--Hastings (MH) provides one way to construct such a
kernel, see the following example.
\begin{example}[Random coordinate flips]\label{mh:example-coordinate}
Let $\cW=\{0,1\}^d$ and assume $p_0(w)>0$ for every $w\in\cW$.
Choose a coordinate $I$ uniformly from $\{1,\ldots,d\}$ and propose to
flip it. Writing $w^{(i)}$ for $w$ with its $i$th bit replaced by $1-w_i$, let:
\begin{equation}
	\label{mh:coordinate-kernel}
	q(w, \d v)=\frac{1}{d}\sum_{i=1}^d \delta_{w^{(i)}}(\d v).
\end{equation}
One accepts the flip with probability
\begin{equation}
	\label{mh:acceptance}
 a_s(w,i) = 1\wedge\frac{h_s(w^{(i)})}{h_s(w)},
 \qquad h_s(w)=L_s(w)p_0(w),
\end{equation}
and otherwise keep $w$. The resulting exploration kernel is
\[
 K_s(w,\d v)=\frac1d\sum_{i=1}^d
 \left[a_s(w,i)\delta_{w^{(i)}}(\d v)
       +(1-a_s(w,i))\delta_w(\d v)\right].
\]
It holds that 
$p_s(w)a_s(w,i)=\min\{p_s(w),p_s(w^{(i)})\}
=p_s(w^{(i)})a_s(w^{(i)},i)$ and so the detailed balance gives $p_sK_s=p_s$. The regularity condition~\eqref{mh:kernel-lipschitz} in
Theorem~\ref{mh:convergence} holds automatically in this discrete setting.
\end{example}
We show numerically that adding such a MH exploration mechanism help to improve
the convergence of the particle system in large dimension.

\section{Main results}\label{sec:results}
\subsection{Convergence of the empirical measure towards the posterior}\label{sec:particle-result}
Fix $T>0$. We consider a probability space $(\Omega, \cF, (\cF_t), \P)$ on which
both the original PDMP \eqref{eq:pdmp} and the particle system of
Definition~\ref{def:particle-system} are defined up to time $T$. We recall that $\cF^N$ is
given by \eqref{eq:cFNt}. We set $\P'(\cdot) := \P(\cdot ~|~ \cF^N_t)$, and
denote by $\E'$ the conditional expectation.
Let also $D_{\cW}$ be the diameter of $\cW$ for $\norm{\cdot}_1$.
For a function $g:\cW\to\R$, write
\[
 \Lip(g):=\sup_{\substack{w,v\in\cW\\w\ne v}}
       \frac{\abs{g(w)-g(v)}}{\norm{w-v}_1}.
\]
\begin{assumption}\label{ass:particle-convergence}
For the fixed horizon $T>0$, we impose the following conditions.
\begin{enumerate}[leftmargin=*,itemsep=2pt]
\item There is a finite deterministic constant $L_0\ge0$ such that $\Lip(v_0) \leq L_0$.
\item Almost surely,
$s\mapsto\ell_s:=\Lip(\Lambda_s)$ is measurable and
\[
 \int_0^T\ell_s\,\d s<\infty,
 \qquad \Lip(\lambda^i_{\tau_k^i})<\infty
 \quad\text{for every }(\tau_k^i,i)\in D_T.
\]
The intensities at observed events are evaluated before the state update,
as in~\eqref{eq:posterior-jump}. 
\end{enumerate}
\end{assumption}
Define
\begin{equation}\label{eq:particle-rate}
 \rho_d(L):=
 \begin{cases}
 L^{-1/2},&d=1,\\
 L^{-1/2}\log(1+L),&d=2,\\
 L^{-1/d},&d>2.
 \end{cases}
\end{equation}
\begin{theorem}[Convergence towards the true PDMP posterior]
\label{thm:particle-convergence}
Under Assumptions~\ref{ass:intensities} and \ref{ass:particle-convergence}
, for all $t \leq T$, there exists an a.s finite $\cF^N_t$-measurable random variable $C_t$, independent of $L$, such that the
particle system of Definition~\ref{def:particle-system} satisfies, for every
bounded Lipschitz test function $\phi$ and $t\le T$,
\begin{equation}\label{eq:particle-convergence}
 \E' \left[\abs{p^L_t[\phi]-p_t[\phi]}\right]
 \leq C_t \Lip(\phi) \rho_d(L)
       +\frac{\norm{\phi}_\infty}{\sqrt L}.
\end{equation}
\end{theorem}
\begin{remark} We have as a consequence of this result and its proof:
\begin{enumerate}
	\item For every $\varepsilon>0$,
$\P'(\abs{p^L_t[\phi]-p_t[\phi]}>\varepsilon) \to 0$ as $L \to \infty$.
\item The rate in~\eqref{eq:particle-convergence} is $L^{-1/d}$
when $d>2$. 
\item The constant $C_t$ is explicit in terms of the observed events, its
holds that $C_t = B_t e^{A_t}$ where $A_t, B_t$ are given
by~\eqref{eq:coupling-closure} below.
\item This is a propagation of chaos result: conditionally on $\cF^N_t$, for every fixed
$k$, the marginal distribution of $(w^1_t,\ldots,w^k_t)$ converges to
$p_t^{\otimes k}$. Thus the particles become independent realizations of the
posterior as $L$ becomes large.
\item Convergence in probability also holds jointly over the data and the
	particle randomness. 
\end{enumerate}
\end{remark}
We now prove that the particle algorithm still converges when we add the
mutation mechanism described in Section~\ref{mh:algorithm}. 
Let $K_s(w, \cdot)$ be the exploration kernel,
satisfying~\eqref{mh:kernel-assumptions}. We assume that:
\begin{assumption}[Regularity of the exploration kernel]\label{mh:ass-regularity}
There exists a nonnegative,
$(\cF_s^N)$-progressively measurable
process $(\kappa_s)_{0\le s\le T}$ with
$\int_0^T\kappa_s\,\d s<\infty$ such that for almost every $s\in[0,T]$,
\begin{equation}\label{mh:kernel-lipschitz}
 W_1\bigl(K_s(w,\cdot),K_s(v,\cdot)\bigr)
 \le\kappa_s\norm{w-v}_1,
 \qquad w,v\in\cW.
\end{equation}
Here $W_1$ uses the cost $\norm{w-v}_1$.
\end{assumption}

\begin{theorem}[Convergence with posterior-invariant exploration]\label{mh:convergence}
Grant Assumptions~\ref{ass:intensities}, \ref{ass:particle-convergence}
and~\ref{mh:ass-regularity}.
Augment the particle system of Definition~\ref{def:particle-system} by
the independent rate-$R$ exploration clocks of
Section~\ref{mh:algorithm}. Then, for every bounded Lipschitz function
$\phi$ and every $t\le T$,
\begin{equation}\label{mh:convergence-bound}
 \E'\!\left[\abs{p_t^L[\phi]-p_t[\phi]}\right]
 \le C_t^K\Lip(\phi)\rho_d(L)
       +\frac{\norm{\phi}_\infty}{\sqrt L}
\end{equation}
with the almost surely finite, $\cF_t^N$-measurable constant
\[
 C_t^K=B_t\exp\left(A_t+R\int_0^t(\kappa_s-1)_+\,\d s\right),
 \qquad (x)_+:=\max\{x,0\},
\]
where $A_t,B_t$ are given by~\eqref{eq:coupling-closure} and do not
depend on $L$. 
\end{theorem}

\begin{remark}\label{mh:regularity}
Condition~\eqref{mh:kernel-lipschitz} is equivalently a Lipschitz
condition on the action $\mu\mapsto\mu K_s$ on probability measures:
\[
 W_1(\mu K_s,\nu K_s)\le\kappa_s W_1(\mu,\nu),
 \qquad \mu,\nu\in\cP(\cW).
\]
Indeed, the pointwise condition gives
$\Lip(K_s\phi)\le\kappa_s\Lip(\phi)$, so the displayed bound follows
by Kantorovich--Rubinstein duality; the converse follows by taking Dirac
measures. This regularity is used to control the coupled exploration
jumps. Posterior invariance alone suffices for the mean-field
representation in Proposition~\ref{mh:meanfield}.
If $\kappa_s\le1$ for all $s$, the constant in
Theorem~\ref{thm:particle-convergence} is unchanged.
\end{remark}

\subsection{Consistency of the PDMP posterior}
\label{sec:consistency}
Fix $w^*\in\operatorname{supp}(p_0)$. Write $\P_{w^*}$ for the law of
the experiment in which the Poisson measures drive~\eqref{eq:pdmp}
with parameter fixed at $w^*$, and $\E_{w^*}$ for the corresponding
expectation. This construction applies even when $p_0(\{w^*\})=0$.
In this subsection and Section~\ref{sec:consistency-proof}, almost sure
statements are under $\P_{w^*}$ unless otherwise specified.

We ask whether the posterior $p_t$ computed from the prior $p_0$ by
formula~\eqref{eq:posterior} concentrates at $w^*$ as $t\to\infty$.
All candidates use the same observed record generated at $w^*$.
The bounds~\eqref{eq:intensity-bounds} apply to the reconstructed
intensities along this record. If a candidate's predicted rates differ
from the true rates by a fixed amount for a positive fraction of time,
its likelihood decays exponentially relative to that of $w^*$.
\begin{definition}
	\label{con:def-identifiability}
For $w,w'\in\cW$ and $c>0$, let
\[
 \Delta_t^c(w,w')
 =\bigl\{s\in[0,t]:\max_{1\le i\le p}
       |\lambda_s^i(w)-\lambda_s^i(w')|>c\bigr\}.
\]
We say that $w$ and $w'$ are \emph{separated under $\P_{w^*}$} if
there exist deterministic constants $c,v>0$ such that
\begin{equation}
 \liminf_{t\to\infty}\frac{|\Delta_t^c(w,w')|}{t}\ge v,
 \qquad\P_{w^*}\text{-a.s.}
 \label{con:eq-identifiability}
\end{equation}
Here $|\Delta_t^c(w,w')|$ denotes Lebesgue measure. For each fixed
triple $(w,w',w^*)$, the same $c$ and $v$ must work for almost every
record. They may vary from one triple to another. We call $w^*$
\emph{identifiable} if every $w\ne w^*$ is separated from $w^*$.
\end{definition}

Write the likelihood ratio from~\eqref{eq:likelihood} as
\begin{equation}
 R_t(w):=\frac{L_t(w)}{L_t(w^*)}.
 \label{con:eq-ratio}
\end{equation}
\begin{proposition}\label{con:thm-consistency}
Under the intensity bounds~\eqref{eq:intensity-bounds}, for each fixed
candidate $w$ separated from $w^*$ there is a deterministic rate
$\gamma(w)>0$, which may depend on $w^*$, such that
\begin{equation}
 \limsup_{t\to\infty}\frac1t\log R_t(w)\le-\gamma(w),
 \qquad\P_{w^*}\text{-a.s.}
\label{con:eq-exponential-decay}
\end{equation}
\end{proposition}

\begin{corollary}
	\label{con:cor-finite}
Assume~\eqref{eq:intensity-bounds}. If $\cW$ is finite, $p_0(\{w^*\})>0$
and $w^*$ is identifiable, then $p_t(\{w^*\}) \rightarrow 1$, $\P_{w^*}$-almost surely.
Equivalently, $p_t$ converges to $\delta_{w^*}$ in total variation.
\end{corollary}
\begin{proof}
Keeping only the contribution of $w^*$ in the denominator
of~\eqref{eq:posterior} gives, for $F=\cW\setminus\{w^*\}$,
\[
 p_t(F)\le\sum_{w\in F} R_t(w)\frac{p_0(\{w\})}{p_0(\{w^*\})}.
\]
By Proposition~\ref{con:thm-consistency}, all terms of this finite sum
converge to zero.
\end{proof}
If $\cW$ is not finite, an additional assumption is needed to obtain the
concentration of the posterior distribution. 
\begin{assumption}
	\label{con:ass-regularity}
Under $\P_{w^*}$, there is
a nonnegative predictable, locally bounded process $(k_s)_{s\ge0}$ such
that, almost surely, for all $s \geq 0$, $1 \leq i\leq p$ and
$w,v\in\cW$,
\[
 |\lambda_s^i(w)-\lambda_s^i(v)|\le k_s\norm{w-v}_1.
\]
We also assume that $\P_{w*}$ almost surely, it holds that $\limsup_{t\to\infty}J_t/t<\infty$ , where:
\begin{equation}\label{con:eq-average-sensitivity}
 J_t:=p \int_0^t k_s\,\d s
       +\frac{1}{\underline\lambda}\sum_{i=1}^p\int_0^t k_s\,\d N_s^i.
\end{equation}
\end{assumption}
The two terms in $J_t$ account for sensitivity between events and at
event times, respectively. By~\eqref{eq:likelihood}, $J_t/t$ bounds the
Lipschitz constant of $t^{-1}\log L_t$.

\begin{theorem}
	\label{con:thm-general-prior}
Let $\cW$ be compact and $p_0$ be any prior with $w^*\in\operatorname{supp}(p_0)$.
Assume the intensity bounds~\eqref{eq:intensity-bounds} and
Assumption~\ref{con:ass-regularity}. If $w^*$ is identifiable, then  $\P_{w*}$
almost surely:
\begin{equation}\label{con:eq-general-concentration}
	p_t \left(\{w\in\cW:\norm{w-w^*}_1<\varepsilon\} \right)\rightarrow_{t
	\to \infty} 1
 \qquad \text{ for every }\varepsilon>0.
\end{equation}
More generally, for each compact set $F\subseteq\cW$, separation
of every $w\in F$ from $w^*$ implies that $p_t(F) \rightarrow 0$ almost surely.
\end{theorem}

In the neuron model, a spike of neuron $i$ resets its potential to zero.
If the next spike is from neuron $j\ne i$, the reconstructed potential of
$i$ immediately after that spike is exactly $w_{ji}$. Such pairs followed
by a fixed interval of silence occur with positive frequency. This provides the
seperation argument:
\begin{proposition}[Consistency of the connectivity posterior]
\label{con:prop-neurons}
Consider the neuron network of Definition~\ref{def:neurons} with known decay rate $a>0$,
weights $w_{ji}\in\R$ and no self-recurrence, $w_{ii}=0$.
The weights are coordinates of $w$, which may also include unknown
initial potentials as in Remark~\ref{rem:random-initialization}. Assume
that for some $L_0<\infty$,
\begin{equation}\label{eq:initial-lipschitz}
 |v_0^i(w)-v_0^i(v)|\le L_0\norm{w-v}_1,
 \qquad w,v\in\cW,\quad 1\le i\le p.
\end{equation}
Suppose the activation function $f$ is strictly increasing on $\R$,
Lipschitz and satisfies
\[
 0<\underline\lambda\le f(x)\le\overline\lambda,
 \qquad x\in\R.
\]
Then any two candidates with different connectivity weights are separated,
and Assumption~\ref{con:ass-regularity} holds. Consequently, on any compact
parameter space $\cW$, for every prior $p_0$ with
$w^*\in\operatorname{supp}(p_0)$, the posterior concentrates at the true
weights in the sense that, almost surely,
\[
 p_t \left(\left \{w:\sum_{i=1}^p\sum_{j\ne i}|w_{ji}-w^*_{ji}|
 \geq \varepsilon\right\} \right) \rightarrow_{t \rightarrow \infty} 0
 \qquad\text{for every }\varepsilon>0.
\]
\end{proposition}

\section{Proof of consistency}
\label{sec:consistency-proof}

\subsection{Consistency under identifiability}

In the following, we denote by $\Phi,\Psi:(0,\infty)^2\to\R$ the functions
\begin{equation}
 \Phi(x,y)=y\log\frac{x}{y}+y-x,
 \qquad
 \Psi(x,y)=y\log^2\frac{x}{y}.
 \label{con:eq-phi-psi}
\end{equation}

\begin{lemma}
\label{con:lem-phi}
For $x,y>0$, $\Phi(x,y)<0$ unless $x=y$, in which case $\Phi(x,y)=0$.
Consequently, for every $c>0$ there is $h>0$ such that  for all $x,y \in
[\underline\lambda,\overline\lambda]$:

\[
 |x-y|\geq c \implies \Phi(x,y) \leq -h.
\]
\end{lemma}
\begin{proof}
Using the change of variable $x/y=u$, we can rewrite
$\Phi(x,y)=y(\log u+1-u)$. The function $u\mapsto\log u+1-u$ is strictly
concave, with unique maximum $0$ attained at $u=1$. The last assertion follows
by continuity and compactness.
\end{proof}

\begin{proof}[Proof of Proposition~\ref{con:thm-consistency}]
Fix a candidate $w$ separated from $w^*$. By eq.~\eqref{eq:likelihood},
\[
	\frac{1}{t} \log R_t(w) =\frac{1}{t} \sum_{i=1}^p\int_0^t
      \log\frac{\lambda_s^i(w)}{\lambda_s^i(w^*)}\,\d N_s^i
      + \frac{1}{t} \sum_{i=1}^p \int_0^t
      \left(\lambda_s^i(w^*)-\lambda_s^i(w)\right) \d s.
\]
Since $\lambda^i(w^*)$ is the bounded predictable intensity of $N^i$
under $\P_{w^*}$ with respect to the observation filtration,
the process
\[
 M_t^i:=N_t^i-\int_0^t\lambda_s^i(w^*)\,\d s
\]
is a square-integrable $(\P_{w^*},\cF_t^N)$-martingale. Therefore, we obtain:
\begin{equation}
 \frac1t\log R_t(w)
 =H_t+\frac1t\sum_{i=1}^p A_t^i,
 \label{con:eq-decomposition}
\end{equation}
with
\[
 H_t=\frac1t\sum_{i=1}^p\int_0^t
     \Phi\bigl(\lambda_s^i(w),\lambda_s^i(w^*)\bigr)\,\d s,
 \qquad
 A_t^i=\int_0^t\log\frac{\lambda_s^i(w)}{\lambda_s^i(w^*)}\,\d M_s^i.
\]
Choose $c,v>0$ from the separation condition and $h>0$ from
Lemma~\ref{con:lem-phi}. At each time in $\Delta_t^c(w,w^*)$ at least
one of the $p$ integrands in $H_t$ is at most $-h$. All integrands are
nonpositive at every time, so
\[
 H_t \le -h\,\frac{|\Delta_t^c(w,w^*)|}{t},
 \qquad
 \limsup_{t\to\infty}H_t\le-hv\quad\P_{w^*}\text{-a.s.}
\]

For the second term, $A^i$ is a square-integrable martingale, with predictable
quadratic variation
\begin{align*}
 \langle A^i\rangle_t
 &=\int_0^t\log^2\frac{\lambda_s^i(w)}{\lambda_s^i(w^*)}
                \lambda_s^i(w^*)\,\d s\\
 &=\int_0^t\Psi\bigl(\lambda_s^i(w),\lambda_s^i(w^*)\bigr)\,\d s
 \le\overline\lambda\log^2\!\left(
              \overline\lambda / \underline\lambda\right)t.
\end{align*}
Thus $\E_{w^*}[(A_t^i)^2]=\E_{w^*}[\langle A^i\rangle_t]\le Ct$, and
Lemma~\ref{con:lem-martingale} gives $A_t^i/t\to0$ almost surely. Combining
these estimates in \eqref{con:eq-decomposition} proves
\eqref{con:eq-exponential-decay} with $\gamma(w)=hv$.
\end{proof}

\begin{proof}[Proof of Theorem~\ref{con:thm-general-prior}]
Fix a nonempty compact set $F$ of candidates separated from $w^*$, and
write $q_t(w)=t^{-1}\log R_t(w)$ for $t>0$. Proposition~\ref{con:thm-consistency}
gives a strictly negative upper bound on $\limsup_{t\to\infty}q_t(w)$
for each fixed $w\in F$. We first make this bound uniform on $F$.
Since $\log$ is $1/\underline\lambda$-Lipschitz on
$[\underline\lambda,\overline\lambda]$, the likelihood formula and
Assumption~\ref{con:ass-regularity} give, simultaneously for all $w,v\in\cW$,
\begin{equation}\label{con:eq-likelihood-equicontinuity}
 |q_t(w)-q_t(v)|\le\frac{J_t}{t}\norm{w-v}_1,
 \qquad q_t(w^*)=0.
\end{equation}

For each integer $m\ge1$, the balls
\[
 \left\{B_{\gamma(w)/(4m)}(w):w\in F\right\}
\]
cover $F$, where $\gamma(w)$ is given by~\eqref{con:eq-exponential-decay}.
Choose a finite subcover with
centers $w_{m,1},\ldots,w_{m,r_m}$ and set
$\gamma_{m,j}=\gamma(w_{m,j})$. For fixed $w^*$ and $F$ we choose
all these covers before observing the record. There are only countably
many centers as $m$ varies, so
\eqref{con:eq-exponential-decay} holds at all of them on one event
of probability one.

On this event, intersected with the event in
Assumption~\ref{con:ass-regularity}, choose an integer $m$ such that
$J_t/t\le m$ for all sufficiently large $t$. At each of the finitely
many centers of its cover, eventually
$q_t(w_{m,j})\le-\gamma_{m,j}/2$. For a point $w$ in the corresponding
ball, \eqref{con:eq-likelihood-equicontinuity} therefore gives
\[
 q_t(w)\le-\frac{\gamma_{m,j}}2
              +m\frac{\gamma_{m,j}}{4m}
          =-\frac{\gamma_{m,j}}4.
\]
Consequently, for all sufficiently large $t$,
\begin{equation}\label{con:eq-uniform-likelihood-decay}
 \sup_{w\in F}q_t(w)\le-\eta,
 \qquad \eta:=\frac14\min_{1\le j\le r_m}\gamma_{m,j}>0.
\end{equation}
The choice of $m$, and hence $\eta$, may depend on the observed path.

It remains to lower-bound the normalizing integral. Set
$\rho=\eta/(2m)>0$. By~\eqref{con:eq-likelihood-equicontinuity}, eventually
$q_t(v)\ge-m\rho\ge-\eta/2$ for every $v\in B_\rho(w^*)$.
Once the observed path and $F$ are fixed, $\rho$ and $\eta$
are independent of $t$. The support condition holds for every positive
radius, so it gives $p_0(B_\rho(w^*))>0$ even for this path-dependent
choice of $\rho$. Since $R_t(w)=e^{tq_t(w)}$, for all sufficiently large
$t$ we have
\begin{align*}
 \int_F R_t(w)p_0(\d w)
 &\le p_0(F)e^{-\eta t}\le e^{-\eta t},\\
 \int_{\cW}R_t(w)p_0(\d w)
 &\ge\int_{B_\rho(w^*)}R_t(w)p_0(\d w)
 \ge p_0(B_\rho(w^*))e^{-\eta t/2}.
\end{align*}
Dividing these bounds in Bayes' formula gives
\[
 p_t(F)
 =\frac{\int_F R_t(w)p_0(\d w)}
        {\int_{\cW}R_t(w)p_0(\d w)}
 \le\frac{e^{-\eta t/2}}{p_0(B_\rho(w^*))}
 \longrightarrow0.
\]
If $w^*$ is identifiable, apply this result to the compact sets
$F_n=\{w\in\cW:\norm{w-w^*}_1\ge 1/n\}$ for $n\ge1$.
On one event of probability one, $p_t(F_n)\to0$ for every $n$.
Every neighbourhood of $w^*$ contains the complement of some $F_n$,
which proves~\eqref{con:eq-general-concentration} and weak convergence.
\end{proof}
\begin{remark}[Interpretation of the exponential bound]
\label{con:rem-fixed-radius}
The proof gives exponential decay of the posterior mass outside each
fixed ball about an identifiable $w^*$. This is compatible with a
distribution whose width is of order $t^{-1/2}$. For example, in one
dimension the Gaussian measures $\nu_t=\mathcal N(w^*,\sigma^2/t)$,
with $\sigma>0$, satisfy
\[
 \nu_t\bigl(\{y:|y-w^*|\ge\varepsilon\}\bigr)
 \le 2\exp\!\left(-\frac{t\varepsilon^2}{2\sigma^2}\right).
\]
\end{remark}

\subsection{Identifiability of the connectivity weights}

\begin{proof}[Proof of Proposition~\ref{con:prop-neurons}]
Fix two candidates $w,w'$ whose weights differ on a connection $j\to i$.
To separate them we use a spike of neuron $i$ to reset both reconstructed
potentials, then a spike of neuron $j$, followed by an interval without spikes.

Restrict the independent driving Poisson measures $\Pi^1,\ldots,\Pi^p$
to $\R_+\times[0,\overline\lambda]$. Under $\P_{w^*}$ they have intensity
$\d s\,\d z$ and
\[
 N_t^\ell=\int_0^t\int_0^{\overline\lambda}
       \indic{z\le\lambda_s^\ell(w^*)}\,\Pi^\ell(\d s,\d z),
 \qquad\ell\in\{1,\ldots,p\}.
\]
The lower bound on the intensities ensures that every atom with mark
$z\le\underline\lambda$ produces a spike.

Fix $\delta>0$. In each block $[k\delta,(k+1)\delta)$, let $E_k^\delta$ be
the event that there is exactly one atom of $\Pi^i$ in
\[
 [k\delta,k\delta+\delta/3)\times[0,\underline\lambda],
\]
exactly one atom of $\Pi^j$ in
\[
 [k\delta+\delta/3,k\delta+2\delta/3)\times[0,\underline\lambda],
\]
and no other atom of any of the $p$ Poisson measures anywhere in that block.
These events are independent and have the same probability
\begin{equation}
 \P_{w^*}(E_k^\delta)=\pi_\delta
 :=\exp(-p\overline\lambda\delta)
       \left(\frac{\underline\lambda\delta}{3}\right)^2>0.
 \label{con:eq-forcing-probability}
\end{equation}

On $E_k^\delta$,  there are exactly two spikes in the
block: first neuron $i$ spikes and resets its potential to zero; then neuron
$j$ spikes at a time $\sigma_k\in[k\delta+\delta/3,k\delta+2\delta/3)$.
Since there are no other spikes, for
$s\in I_k:=[k\delta+2\delta/3,(k+1)\delta)$ we have
\[
 V_s^i(w)=w_{ji}e^{-a(s-\sigma_k)},
 \qquad
 V_s^i(w')=w'_{ji}e^{-a(s-\sigma_k)}.
\]
The other connections, even if they differ between $w$ and $w'$, do not
contribute on this event. Strict monotonicity and continuity of $f$ imply
\[
 c:=\frac12\min_{u\in[e^{-a\delta},1]}
       |f(uw_{ji})-f(uw'_{ji})|>0.
\]
Consequently, $|\lambda_s^i(w)-\lambda_s^i(w')|>c$ throughout $I_k$,
apart from irrelevant endpoints.

The intervals $I_k$ are disjoint and have length $\delta/3$. Hence
\[
 |\Delta_t^c(w,w')|
 \ge\frac\delta3\sum_{k=0}^{\lfloor t/\delta\rfloor-1}\indic{E_k^\delta}.
\]
The strong law of large numbers and \eqref{con:eq-forcing-probability} give
\[
 \liminf_{t\to\infty}\frac{|\Delta_t^c(w,w')|}{t}
 \ge\frac{\pi_\delta}{3}>0,\qquad\P_{w^*}\text{-a.s.}
\]
Thus $v=\pi_\delta/3$ works for every true parameter, and $c$ depends
on the two candidate weights on the chosen connection.

We now verify Assumption~\ref{con:ass-regularity}. Write
$N_t=\sum_{i=1}^p N_t^i$, $b=p\overline\lambda$ and $L_f=\Lip(f)$, and
define the exponentially weighted spike count
\[
 Z_t:=\int_0^t e^{-a(t-s)}\,\d N_s,\qquad
 k_s:=L_f\bigl(Z_{s-}+L_0e^{-as}\bigr).
\]
The process $k$ is predictable and locally bounded. In the reconstruction
formula~\eqref{eq:neuron-reconstruction}, all candidates share the same
reset times. Their initial values contribute only before the
first reset of neuron $i$. Since the weights are coordinates of the
parameter, \eqref{eq:initial-lipschitz} gives
\begin{align*}
 |V_{s-}^i(w)-V_{s-}^i(v)|
 &\le e^{-as}|v_0^i(w)-v_0^i(v)|
       +\sum_{j\ne i}|w_{ji}-v_{ji}|
       \int_{[0,s)} e^{-a(s-u)}\,\d N_u^j\\
 &\le\bigl(L_0e^{-as}+Z_{s-}\bigr)\norm{w-v}_1.
\end{align*}
Thus $k_s$ bounds the intensity Lipschitz constants.
The observed process $N$ is a thinning of
$P_t=\sum_i\Pi^i((0,t]\times[0,\overline\lambda])$, a Poisson process
of rate $b$. In particular,
\[
 \limsup_{t\to\infty}\frac{N_t}{t}\le b\quad\P_{w^*}\text{-a.s.},
 \qquad
 \sup_{t\ge0}\E_{w^*}[Z_t^2]\le\frac{b}{2a}+\frac{b^2}{a^2}.
\]
The second bound follows by dominating $Z_t$ by
$\int_0^t e^{-a(t-s)}\,\d P_s$, whose variance and mean are respectively
$b(1-e^{-2at})/(2a)$ and $b(1-e^{-at})/a$. Moreover,
\[
 \int_0^t Z_s\,\d s=\frac{N_t-Z_t}{a}\le\frac{N_t}{a}.
\]
Since the driving measures almost surely have no simultaneous atoms
in time, $N$ has unit jumps and intensity $\Lambda_s(w^*)$.
The martingale
\[
 U_t:=\int_0^t Z_{s-}\bigl(\d N_s-\Lambda_s(w^*)\,\d s\bigr)
\]
satisfies
\[
 \E_{w^*}[U_t^2]=\E_{w^*}\!\left[\int_0^t Z_{s-}^2\Lambda_s(w^*)\,\d s\right]
 \le b\left(\frac{b}{2a}+\frac{b^2}{a^2}\right)t.
\]
Lemma~\ref{con:lem-martingale} gives $U_t/t\to0$ almost surely. Since
$\Lambda_s(w^*)\le b$, we obtain
\[
	\limsup_{t\to\infty}\frac{1}{t}\int_0^t Z_{s-}\,\d N_s
 \le\frac{b^2}{a}\quad\P_{w^*}\text{-a.s.}
\]
The added term $L_0e^{-as}$ makes no contribution to the long-time
average: $\int_0^\infty e^{-as}\,\d s=1/a$ and
\[
 \E_{w^*}\!\left[\int_0^\infty e^{-as}\,\d N_s\right]\le\frac ba<\infty,
\]
so the latter integral is finite almost surely.
It follows that the sensitivity in~\eqref{con:eq-average-sensitivity}
satisfies
\[
 \limsup_{t\to\infty}\frac{J_t}{t}
 \le\frac{L_f}{a}\left(pb+\frac{b^2}{\underline\lambda}\right)<\infty
 \quad\P_{w^*}\text{-a.s.}
\]
For each $\varepsilon>0$, the candidates whose weights differ from the
true weights by at least $\varepsilon$ in the $\ell^1$ norm form a compact
set. Each is separated from $w^*$ by the first part of the proof.
The compact-set assertion of Theorem~\ref{con:thm-general-prior} applied
at the countable radii $\varepsilon=1/n$ gives the stated concentration.
\end{proof}

\section{Proof of convergence of the particle system}\label{sec:particle-proof}
\subsection{Without exploration}
We work conditionally on $\cF^N_T$, so the observed path is fixed.
The auxiliary space $(\Omega',\cG,(\cG_t),\P')$ supports the particle
randomness, independent of the observations. On the product space we
require all particle states at time $t$ to be $\cF^N_t\otimes\cG$-measurable.
For any bounded $X_t$ with this measurability, independence gives
\[
 \E'[X_t]=\E[X_t\mid\cF^N_T]=\E[X_t\mid\cF^N_t].
\]
Put $\overline\Lambda=p\overline\lambda$ and $\ell_s=\Lip(\Lambda_s)$.
All Wasserstein distances $W_1$ below use the cost $\norm{w-w'}_1$.
Write $\mathcal P_{\mathrm{pred}}$ for the predictable $\sigma$-field of
the particle filtration $(\cG_s)$ on $\Omega'\times(0,T]$.
We first represent the posterior as the conditional law of a
McKean--Vlasov jump process. Independent copies of this process provide
the comparison system for the interacting particles; we then couple the
two systems to estimate their difference.

\subsubsection{Mean-field particle system}\label{sec:meanfield}
Almost surely, there are finitely many observed events on $(0,T]$, with
distinct times.
Let $\Pi$ be a
Poisson random measure on
$\R_+\times[0,\overline\Lambda]\times[0,1]$, with intensity
$\d s\,\d z\,\d u$. Attach to each observed event $(\tau_k^i,i)$ a
uniform mark $U_k^i$ on $[0,1]$. These marks are mutually independent and
independent of $\Pi$ and $\cG_0$. We set:
\[
 \cQ:=\sum_{i=1}^p\sum_{0<\tau_k^i\le T}
          \delta_{(U_k^i,i,\tau_k^i)}
 \quad\text{on }[0,1]\times\{1,\ldots,p\}\times(0,T].
\]
The second coordinate records the event type; $k$ enumerates the events
of that type. Conditionally on $\cF^N_T$, the times and types are fixed and only
the uniform marks are random. We use a filtration for which $\Pi$ has the
stated intensity and each $U_k^i$ is revealed at $\tau_k^i$, independently
of $\cG_{\tau_k^i-}$.

\begin{definition}[Solution of the McKean--Vlasov equation]
\label{def:meanfield-solution}
A $\cW$-valued, $(\cG_t)$-adapted c\`adl\`ag process
$(\bar w_t)_{0\le t\le T}$, with conditional law
$\mu_t=\operatorname{Law}(\bar w_t\mid\cF^N_t)$, is a solution
with initial law $p_0$ if $\bar w_0\sim p_0$ and there exist sampling maps
$f,f^1,\ldots,f^p$ with values in $\cW$, jointly
$\mathcal P_{\mathrm{pred}}\otimes\mathcal B([0,1])$-measurable,
satisfying the sampling identities~\eqref{eq:meanfield-sampling-laws}
below, such that, $\P'$-almost surely for every $t\in[0,T]$,
\begin{equation}\label{eq:meanfield-sde}
 \begin{split}
 \bar w_t={}&\bar w_0
 +\int_{(0,t]}\int_0^{\overline\Lambda}\int_0^1
       \indic{z\le\Lambda_s(\bar w_{s-})}
       \bigl(f_s(u)-\bar w_{s-}\bigr)\,\Pi(\d s,\d z,\d u)\\
 &+\int_{[0,1]\times\{1,\ldots,p\}\times(0,t]}
       \bigl(f_s^i(u)-\bar w_{s-}\bigr)\,\cQ(\d u,\d i,\d s),
 \end{split}
\end{equation}
The required sampling identities are
\begin{equation}\label{eq:meanfield-sampling-laws}
 \begin{aligned}
 \bigl(f_s(\omega,\cdot)\bigr)_\#\cU_{[0,1]}&=\mu_{s-}
 &&\text{for }\d s\otimes\P'\text{-almost every }(s,\omega),\\
 \bigl(f^i_{\tau_k^i}(\omega,\cdot)\bigr)_\#\cU_{[0,1]}
 &=r^i_{\tau_k^i}(\mu_{\tau_k^i-})
 &&\P'\text{-a.s. for every }i,k\text{ with }0<\tau_k^i\le T.
 \end{aligned}
\end{equation}
Here $g_\#\cU_{[0,1]}$ is the image of the uniform law under $g$, and
$r^i_s$ is given by~\eqref{eq:posterior-jump}.
In particular, each event map $(\omega,u)\mapsto
f^i_{\tau_k^i}(\omega,u)$ is
$\cG_{\tau_k^i-}\otimes\mathcal B([0,1])$-measurable.
\end{definition}
\begin{remark}
	\begin{enumerate}
		\item The first integral replaces a particle at $w$, at rate $\Lambda_s(w)$,
by a draw from its own law $\mu_{s-}$. The second integral is the finite sum
\[
 \sum_{i=1}^p\sum_{k:\,0<\tau_k^i\le t}
 \bigl(f^i_{\tau_k^i}(U_k^i)-\bar w_{\tau_k^i-}\bigr).
\]
Since $\Pi$ almost surely has no atom at an observed time, this integral
resets the particle at $\tau_k^i$ to a draw from
$r^i_{\tau_k^i}(\mu_{\tau_k^i-})$.
Thus~\eqref{eq:meanfield-sde} describes the complete dynamics, including
all observed events. Its dependence on the unknown law $\mu$ makes it a
McKean--Vlasov equation.

		\item The existence of these sampling maps $f, f^1, \cdots, f^p$ is part of the definition.
		\item In~\eqref{eq:meanfield-sampling-laws}, the pushforward is taken in the
uniform variable $u$ for each fixed history $\omega$. The qualification
$\P'$-almost surely refers to this history: although $\mu$ is deterministic
for a fixed observed path, the sampling maps may depend on the random particle
past, as in the coupling below. We require their pushforwards to equal
the prescribed measures for almost every history and, in the first line,
for Lebesgue-almost every time.
\item The event identities are imposed separately
because $\cQ$ has atoms at the observed times. These are requirements on
the samplers; the almost-sure formulation permits changes on null sets.
For the standalone process, the deterministic samplers constructed in
Appendix~\ref{app:measurable-sampling} satisfy these identities for every
$\omega$.

Appendix~\ref{app:measurable-sampling} constructs the sampling maps with
these measurability properties. For $f^i$, only its values at observations
of type $i$ matter; the pre-event measurable maps can be extended
predictably by a fixed point of $\cW$ at all other times.
	\end{enumerate}
\end{remark}

For a given probability measure $\mu$, the generator between observed
events is
\begin{equation}\label{eq:meanfield-generator}
 \bar\cL_t^\mu\phi(w)
 =\Lambda_t(w)\int_{\cW}(\phi(v)-\phi(w))\mu(\d v).
\end{equation}

\begin{proposition}[McKean--Vlasov representation of the posterior]
\label{prop:meanfield}
For every observed path as above, there exists a solution of the
McKean--Vlasov equation in the sense of
Definition~\ref{def:meanfield-solution}. Every such solution has conditional
law equal to the posterior:
\[
 \operatorname{Law}(\bar w_t\mid\cF^N_t)=p_t,
 \qquad 0\le t\le T.
\]
In particular, independent copies of a solution have joint conditional
law $p_t^{\otimes L}$ at every time $t\le T$.
\end{proposition}
\begin{proof}
Using the generator~\eqref{eq:meanfield-generator} with $\mu=\mu_t$ gives,
for every bounded measurable test function $\phi$ and almost every $t$
between observed events,
\[
 \frac{\d}{\d t}\mu_t[\phi]
 =\mu_t[\Lambda_t]\mu_t[\phi]-\mu_t[\phi\Lambda_t].
\]
At an observed event $\tau=\tau_k^i$, the atom $(U_k^i,i,\tau)$ of $\cQ$
in~\eqref{eq:meanfield-sde} gives $\bar w_\tau=f^i_\tau(U_k^i)$.
Predictability of $f^i$ and independence of the fresh mark from
$\cG_{\tau-}$ imply, by~\eqref{eq:meanfield-sampling-laws},
\[
 \E'[\phi(\bar w_\tau)\mid\cG_{\tau-}]
 =\int_0^1\phi(f^i_\tau(u))\,\d u
 =r^i_\tau(\mu_{\tau-})[\phi].
\]
Taking expectations yields $\mu_\tau=r^i_\tau(\mu_{\tau-})$.
Thus $\mu_t$ and $p_t$ satisfy the
same nonlinear evolution~\eqref{eq:posterior-dual}, with the same initial
measure. We prove uniqueness of this evolution.

On an interval $[t_0,t]$ containing no observed event after $t_0$, set
$\varepsilon_s=\mu_s-p_s$. Subtracting the two equations yields
\[
 \begin{split}
 \varepsilon_t[\phi]=\varepsilon_{t_0}[\phi]
 +\int_{t_0}^t\bigl(&\mu_s[\Lambda_s]\varepsilon_s[\phi]
                 +p_s[\phi]\varepsilon_s[\Lambda_s]\\
                 &-\varepsilon_s[\phi\Lambda_s]\bigr)\,\d s.
 \end{split}
\]
Since $\norm{\Lambda_s}_\infty\le\overline\Lambda$, taking the supremum over
$\norm{\phi}_\infty\le1$ yields
\[
 \norm{\varepsilon_t}_{\rm TV}
 \le\norm{\varepsilon_{t_0}}_{\rm TV}
       +3\overline\Lambda\int_{t_0}^t\norm{\varepsilon_s}_{\rm TV}\,\d s.
\]
Here the total variation norm is the supremum over bounded measurable test
functions of absolute value at most one. Gr\"onwall's lemma shows that
$\mu_{t_0}=p_{t_0}$ implies $\mu_t=p_t$ until the next observed event.
At that event, equality is preserved because
\[
 \mu_\tau=r^i_\tau(\mu_{\tau-})=r^i_\tau(p_{\tau-})=p_\tau.
\]
Starting from $\mu_0=p_0$ and iterating over the finitely many observed
events proves the conditional-law identity for every $t\le T$.

For existence, use Appendix~\ref{app:measurable-sampling} to choose
sampling maps with laws $p_{s-}$ between observed events and
$p_\tau=r^i_\tau(p_{\tau-})$ at each observed event $\tau=\tau_k^i$.
With these laws fixed, construct~\eqref{eq:meanfield-sde} recursively from
an independent initial value of law $p_0$, the atoms of $\Pi$, and the
atoms of $\cQ$. There are almost surely finitely many such atoms on
$[0,T]$, so this defines an adapted c\`adl\`ag process. Its law $\nu_t$
satisfies the linear equation
\[
 \frac{\d}{\d t}\nu_t[\phi]
 =p_t[\phi]\nu_t[\Lambda_t]-\nu_t[\phi\Lambda_t]
\]
between observed events, with resets to $p_\tau$. The posterior $p_t$
solves this equation, and the same total variation argument gives $\nu_t=p_t$. The constructed process
therefore satisfies~\eqref{eq:meanfield-sampling-laws} and is a solution
in the sense of Definition~\ref{def:meanfield-solution}.

\end{proof}

We now take $L$ such independent copies
$\bar w^1_t,\ldots,\bar w^L_t$ and define their empirical measure by
\[
 \bar p^L_t:=\frac1L\sum_{l=1}^L\delta_{\bar w^l_t}.
\]
Proposition~\ref{prop:meanfield} identifies this as an empirical measure
of the posterior. Replacing the law $\mu_t$ in the McKean--Vlasov
resampling rules by an interacting empirical measure gives the particle
algorithm of Definition~\ref{def:particle-system}. The remainder of the
proof compares that algorithm with these independent copies.

\subsubsection{Two estimates for the coupling}
We first recall a result of Fournier and Guillin~\cite{bib:fournier-guillin}.
If $X_1,\ldots,X_L$ are independent with common law $\mu$ supported on
$\cW$, then, for a constant $M_{\cW}$ independent of $\mu$ and $L$,
\begin{equation}\label{eq:empirical-wasserstein}
 \E'\!\left[W_1\left(\frac1L\sum_{l=1}^L\delta_{X_l},\mu\right)\right]
 \le M_{\cW}\rho_d(L).
\end{equation}
Second, we note that:
\begin{lemma}
\label{lem:boltzmann-gibbs}
For $p,p'\in\cP(\cW)$, the transform
$r^i_s(p)[\phi]=p[\lambda^i_s\phi]/p[\lambda^i_s]$ satisfies
\begin{equation}\label{eq:boltzmann-gibbs-lipschitz}
 W_1(r^i_s(p),r^i_s(p'))\le C^i_s W_1(p,p'),\qquad
 C^i_s:=\frac{\overline\lambda+2D_{\cW}\Lip(\lambda^i_s)}
 {\underline\lambda}.
\end{equation}
\end{lemma}
\begin{proof}
We use the Kantorovich--Rubinstein formulation. Fix $w_0\in\cW$.
Since subtracting a constant does not affect the difference of two probability
integrals, it suffices to consider $\Lip(\phi)\le1$, $\phi(w_0)=0$;
then $\norm{\phi}_\infty\le D_{\cW}$. Writing $g=\lambda^i_s$ gives
\begin{align*}
 \abs{\frac{p[g\phi]}{p[g]}-\frac{p'[g\phi]}{p'[g]}}
 &\le\frac{\abs{p[g\phi]-p'[g\phi]}}{p[g]}
 +\frac{\abs{p'[g\phi]}}{p'[g]}
      \frac{\abs{p'[g]-p[g]}}{p[g]}\\
 &\le\frac{\overline\lambda+2D_{\cW}\Lip(g)}{\underline\lambda}
       W_1(p,p').
\end{align*}
We used $\Lip(g\phi)\le\overline\lambda+D_{\cW}\Lip(g)$ and
$\abs{p'[g\phi]}\le D_{\cW}p'[g]$. Taking the supremum proves the claim.
\end{proof}

\subsubsection{Coupling the particle systems}\label{sec:coupling-construction}
We compare the interacting particles with independent solutions of
Definition~\ref{def:meanfield-solution}. Inserting their
empirical measure $\bar p^L_t$ in the triangle inequality reduces the
posterior error to
\begin{equation}\label{eq:coupling-split}
 \E'\!\left[\abs{p^L_t[\phi]-\bar p^L_t[\phi]}\right]
 +\E'\!\left[\abs{\bar p^L_t[\phi]-p_t[\phi]}\right].
\end{equation}
The second term is the sampling error for independent draws from $p_t$ and is controlled by \eqref{eq:empirical-wasserstein}.
. To control the first term, we couple
$w^l_t$ and $\bar w^l_t$ using the same Poisson measures/marked processes. To
make our coupling, our natural idea is, given two distributions on the compact
set $\cW$, to find an optimal coupling for
the $W_1$ metric that can be realized as a Borel function of a uniform random variable on
$[0,1]$. This can be done by the universal simulation theorem: see, for example,\ \cite[Theorem~1.2]{bib:pages}.
We also have to make sure our construction has the suitable
measurability/predictability
properties. For that, we use the result collected in Appendix~\ref{app:measurable-sampling}.
Let $\Pi^1,\ldots,\Pi^L$ be independent Poisson measures on
$\R_+\times[0,\overline\Lambda]\times[0,1]$ with intensity $\d s\,\d z\,\d u$.
Set $w^l_0=\bar w^l_0$ with these initial values independent and distributed
according to $p_0$, independently of the Poisson measures. For each label
$l$, define
\[
 \cQ^l:=\sum_{i=1}^p\sum_{k:\,0<\tau_k^i\le T}
           \delta_{(U_k^{i,l},i,\tau_k^i)},
\]
where the marks $U_k^{i,l}$ are independent uniforms, independent of the
Poisson measures and the initial values, and revealed at their respective
observation times. We define then the interacting particle system and the
mean-field counterpart using the same pair $(\Pi^l,\cQ^l)$:
\begin{equation}\label{eq:coupled-particles}
 \begin{aligned}
 w^l_t={}&w^l_0
 +\int_{(0,t]}\int_0^{\overline\Lambda}\int_0^1
       \indic{z\le\Lambda_s(w^l_{s-})}
       (f^L_s(u)-w^l_{s-})\,\Pi^l(\d s,\d z,\d u)\\
 &+\int_{[0,1]\times\{1,\ldots,p\}\times(0,t]}
       (f^{i,L}_s(u)-w^l_{s-})\,\cQ^l(\d u,\d i,\d s),\\
 \bar w^l_t={}&\bar w^l_0
 +\int_{(0,t]}\int_0^{\overline\Lambda}\int_0^1
       \indic{z\le\Lambda_s(\bar w^l_{s-})}
       (f_s(u)-\bar w^l_{s-})\,\Pi^l(\d s,\d z,\d u)\\
 &+\int_{[0,1]\times\{1,\ldots,p\}\times(0,t]}
       (f^i_s(u)-\bar w^l_{s-})\,\cQ^l(\d u,\d i,\d s).
\end{aligned}
\end{equation}
In these equations, $p^L_t=\frac1L\sum_{l=1}^L\delta_{w^l_t}$ is the
empirical probability measure. We choose
\[
 (f^L_s(\omega,u),f_s(\omega,u))
 =\mathsf H(p^L_{s-}(\omega),p_{s-},u),
\]
where $\mathsf H$ is constructed in the appendix. We also set:
 \[ 
  (f_\tau^{i,L}(\omega,u),f_\tau^i(\omega,u)) =\mathsf H (r_\tau^i(p^L_{\tau-}(\omega)),
                 r_\tau^i(p_{\tau-}),u).
 \]
 These choices ensure that:
 \begin{equation}
 \begin{gathered}
 f^L_s(U)\sim p^L_{s-},\qquad f_s(U)\sim p_{s-},\\
 \int_0^1\norm{f^L_s(u)-f_s(u)}_1\,\d u
       =W_1(p^L_{s-},p_{s-}),\qquad U\sim\cU_{[0,1]}.
 \end{gathered}
\end{equation}
The solution of the two equations~\eqref{eq:coupled-particles} are constructed
pathwise jumps by jumps; the jumps being given by the Poisson measures $\Pi^l$
and the marked measures $\cQ^l$. This defines the coupling.

\subsubsection{Proof of Theorem~\ref{thm:particle-convergence}}
First, by Proposition~\ref{prop:meanfield} and
Cauchy--Schwarz, we have:
\begin{equation}\label{eq:meanfield-test-bound}
 \E'\!\left[\abs{\bar p^L_t[\phi]-p_t[\phi]}\right]
 \le\sqrt{\frac{\operatorname{Var}_{p_t}(\phi)}L}
 \le\frac{\norm{\phi}_\infty}{\sqrt L}.
\end{equation}
In addition, the particles $(w^l,\bar w^l)_{l \in 1 \cdots L}$ are exchangeable,
therefore
$e_t:=\E'[\norm{w^l_t-\bar w^l_t}_1]$ does not depend on $l$ and:
\begin{equation}\label{eq:coupled-test-bound}
 \E'\!\left[\abs{p^L_t[\phi]-\bar p^L_t[\phi]}\right]
 \le\frac{\Lip(\phi)}L\sum_{l=1}^L
          \E'[\norm{w^l_t-\bar w^l_t}_1]
 =\Lip(\phi)e_t.
\end{equation}
We therefore seek to control $e_t$. We omit the particle superscript below.
We have:
\begin{align*}
	e_t &= \E' \int_0^t \int_{[0, \overline\Lambda] \times [0, 1]} [
	\norm{f_s(u) - f^L_s(u)}_1 - \norm{w^l_{s-} - \bar{w}^l_{s-}}_1] \indic{z
	\leq \Lambda_s(w^l_{s-}) \wedge \Lambda_s(\bar{w}^l_{s-}) }
	\Pi^l(\d s, \d z, \d u) \\
	    & \quad + \E' \int_0^t \int_{[0, \overline\Lambda] \times [0, 1]} [
	    \norm{f_s(u) - w^l_{s-}}_1 - \norm{w^l_{s-} - \bar{w}^l_{s-}}_1] \indic{
		 \Lambda_s(w^l_{s-})  < z \leq  \Lambda_s(\bar{w}^l_{s-}) }
	\Pi^l(\d s, \d z, \d u) \\
& \quad + \E' \int_0^t \int_{[0, \overline\Lambda] \times [0, 1]} [
\norm{f^L_s(u) - \bar{w}^l_{s-}}_1 - \norm{w^l_{s-} - \bar{w}^l_{s-}}_1] \indic{
\Lambda_s(\bar{w}^l_{s-})  < z \leq  \Lambda_s(w^l_{s-}) }
	\Pi^l(\d s, \d z, \d u) \\
	& \quad + \E' \int_0^t \int_{[0, 1] \times \{1 \cdots p \} }
	[\norm{f^{i,L}_s(u) - f^i_s(u)}_1 -  \norm{w^l_{s-} - \bar{w}^l_{s-}}_1 ]
	\cQ^l(\d u, \d i, \d s) \\
	&=: C^1_t + C^2_t + C^3_t + C^4_t.
\end{align*}
The first term $C^1_t$ corresponds to simultaneous ``algorithmic'' jumps.
We find that:
\[ C^1_t \leq \bar{\Lambda} \int_0^t (\E'[W_1(p^L_{s}, p_{s})] + e_s) \d s. \]
The terms $C^2_t$ and $C^3_t$ corresponds to asynchronous `algorithmic'' jumps. We
therefore find:
\[ C^2_t  + C^3_t \leq D_{\cW} \int_0^t  Lip(\Lambda_s) e_s \d s. \]
Finally, at observed jumps, we have:
\begin{align*}
	C^4_t &\leq \sum_{i = 1}^p \sum_{k:\,\tau_k^i\leq t}
	\left(\E'[W_1(r^i_{\tau_k^i}(p^L_{\tau_k^i-}),
                 r^i_{\tau_k^i}(p_{\tau_k^i-}))]+e_{\tau_k^i-}\right).
\end{align*}
By Lemma~\ref{lem:boltzmann-gibbs}, we obtain
\begin{equation}\label{eq:coupling-jump}
 C_t^4\leq\sum_{i=1}^p\sum_{k:\,\tau_k^i\leq t}
 \left(C^i_{\tau_k^i}\E'[W_1(p^L_{\tau_k^i-},p_{\tau_k^i-})]
       +e_{\tau_k^i-}\right).
\end{equation}
We now bound $\E'[W_1(p^L_s,p_s)]$. We use the triangle
inequality by interleaving $\bar p^L_s$. The measure
\[
 \frac1L\sum_{l=1}^L\delta_{(w^l_s,\bar w^l_s)}
\]
is a coupling of $p^L_s$ and $\bar p^L_s$. Hence, by exchangeability and
\eqref{eq:empirical-wasserstein},
\begin{equation}\label{eq:wasserstein-coupling-bound}
 \E'[W_1(p^L_s,p_s)]
 \le\E'[W_1(p^L_s,\bar p^L_s)]
      +\E'[W_1(\bar p^L_s,p_s)]
 \le e_s+M_{\cW}\rho_d(L).
\end{equation}
Altogether, we find that
\begin{align*}
	e_t & \leq \int_0^t(2\overline\Lambda+D_{\cW}\ell_s)e_s\,\d s
 +\sum_{i=1}^p\sum_{\tau^i_k\le t}(C^i_{\tau^i_k}+1)e_{\tau^i_k-}\\
 & \quad +M_{\cW}\left(\overline\Lambda t+\sum_{i=1}^p\sum_{\tau^i_k\le t}C^i_{\tau^i_k}\right)
       \rho_d(L).
\end{align*}
Applying Gr\"onwall's lemma between successive observations and iterating
the jump bounds yields
\begin{equation}\label{eq:coupling-closure}
 \begin{gathered}
 e_t\le B_t e^{A_t}\rho_d(L),\\
 B_t=M_{\cW}\left(\overline\Lambda t+\sum_{i=1}^p\sum_{\tau^i_k\le t}C^i_{\tau^i_k}\right),
 \\
 A_t=\int_0^t(2\overline\Lambda+D_{\cW}\ell_s)\,\d s
     +\sum_{i=1}^p\sum_{\tau^i_k\le t}(C^i_{\tau^i_k}+1).
 \end{gathered}
\end{equation}
Indeed, the multiplicative factor at each jump is at most
$1+(C^i_{\tau^i_k}+1)\le\exp(C^i_{\tau^i_k}+1)$.
All these quantities are finite for the fixed observed path. Bringing
\eqref{eq:meanfield-test-bound}, \eqref{eq:coupled-test-bound}, and
\eqref{eq:coupling-closure} together proves
\eqref{eq:particle-convergence} with $C_t=B_te^{A_t}$. Markov's
inequality proves convergence in probability.
Finally, for fixed $k$, the joint coupling of the first $k$ particles has
expected total distance at most $ke_t$ from
$(\bar w^1_t,\ldots,\bar w^k_t)$, whose law is $p_t^{\otimes k}$.
This proves the stated propagation of chaos. The
conditional probabilities tend to zero almost surely and are bounded
by one; dominated convergence gives the unconditional assertion.

\subsection{With posterior-invariant exploration}\label{sec:mh-proof}
We retain the notation of
Section~\ref{sec:meanfield}. Let $K_s$ be the Borel, posterior-invariant
kernel of Section~\ref{mh:algorithm}. Introduce a Poisson random measure
$\cM$ on $[0,T]\times[0,1]$ with intensity $R\,\d s\,\d u$,
independent of $\Pi$, the marks of $\cQ$, and the initial value
$\bar w_0\sim p_0$.
For $\mu_t=\operatorname{Law}(\bar w_t\mid\cF^N_t)$, let $f_s,f_s^i$
satisfy~\eqref{eq:meanfield-sampling-laws}, and let $h_s$ be a
$\mathcal P_{\mathrm{pred}}\otimes\mathcal B([0,1])$-measurable
exploration sampler satisfying
\begin{equation}\label{mh:exploration-sampling-law}
 \bigl(h_s(\omega,\cdot)\bigr)_\#\cU_{[0,1]}
 =K_s(\bar w_{s-}(\omega),\cdot)
 \quad\text{for }\d s\otimes\P'\text{-almost every }(s,\omega).
\end{equation}
For example, Lemma~\ref{app:lem-sampler} gives
$h_s(\omega,u)=\mathsf S_{\cW}(K_s(\bar w_{s-}(\omega),\cdot),u)$.
The mean-field process with exploration is explicitly defined by
\begin{equation}\label{mh:meanfield-sde}
 \begin{split}
 \bar w_t={}&\bar w_0
 +\int_{(0,t]}\int_0^{\overline\Lambda}\int_0^1
       \indic{z\le\Lambda_s(\bar w_{s-})}
       \bigl(f_s(u)-\bar w_{s-}\bigr)\,\Pi(\d s,\d z,\d u)\\
 &+\int_{[0,1]\times\{1,\ldots,p\}\times(0,t]}
       \bigl(f_s^i(u)-\bar w_{s-}\bigr)\,\cQ(\d u,\d i,\d s)\\
 &+\int_{(0,t]\times[0,1]}
       \bigl(h_s(u)-\bar w_{s-}\bigr)\,\cM(\d s,\d u).
 \end{split}
\end{equation}
At an atom $(s,u)$ of $\cM$, the last integral replaces the state by
$h_s(u)$, whose conditional law given the past is
$K_s(\bar w_{s-},\cdot)$. Almost surely, the Poisson measures have no
common jump time and no atom at an observed event, so the three update
rules are unambiguous.

To extend the coupling of Section~\ref{sec:coupling-construction}, take
independent copies $\cM^1,\ldots,\cM^L$, independent of all the initial
values and driving randomness used there. Use the same $\cM^l$ for the
pair $(w^l,\bar w^l)$, and choose the exploration samplers by
\begin{equation}\label{mh:coupled-exploration-samplers}
 \bigl(h_s^{l,L}(u),\bar h_s^l(u)\bigr)
 =\mathsf H\bigl(K_s(w^l_{s-},\cdot),
                 K_s(\bar w^l_{s-},\cdot),u\bigr),
\end{equation}
where $\mathsf H$ is the jointly Borel optimal sampler
in~\eqref{app:eq-coupled-sampler}. Add, respectively, the terms
\[
 \begin{aligned}
 &\int_{(0,t]\times[0,1]}
       \bigl(h_s^{l,L}(u)-w^l_{s-}\bigr)\,\cM^l(\d s,\d u),\\
 &\int_{(0,t]\times[0,1]}
       \bigl(\bar h_s^l(u)-\bar w^l_{s-}\bigr)\,\cM^l(\d s,\d u)
 \end{aligned}
\]
to the two equations in~\eqref{eq:coupled-particles}; keep the same
resampling samplers and the same initial coupling $w^l_0=\bar w^l_0$.
For a fixed observed path, the kernel is Borel in time and state, so composition
with the predictable left limits gives predictable samplers by
Proposition~\ref{app:prop-predictable-samplers}. Their conditional
marginals are the prescribed kernel transitions, and
\begin{equation}\label{mh:exploration-coupling}
 \int_0^1\norm{h_s^{l,L}(u)-\bar h_s^l(u)}_1\,\d u
 =W_1\bigl(K_s(w^l_{s-},\cdot),K_s(\bar w^l_{s-},\cdot)\bigr).
\end{equation}
The coupled system is constructed recursively
over the finitely many Poisson atoms and observed events on $[0,T]$.

\begin{proposition}[Mean-field representation with invariant exploration]
\label{mh:meanfield}
Equation~\eqref{mh:meanfield-sde} with initial
law $p_0$ and sampling identities~\eqref{eq:meanfield-sampling-laws}
and~\eqref{mh:exploration-sampling-law} has a solution.
Every solution satisfies
\[
 \operatorname{Law}(\bar w_t\mid\cF^N_t)=p_t,\qquad 0\le t\le T.
\]
Moreover, the comparison particles in the coupling above have joint
conditional law $p_t^{\otimes L}$. These conclusions require only Borel
measurability and posterior invariance of $K_s$.
\end{proposition}

\begin{proof}
We only explain the changes to Proposition~\ref{prop:meanfield}.
For a bounded Borel function $\phi$, write
$K_s\phi(w)=\int_\cW\phi(v)K_s(w,\d v)$. The additional generator is
\[
 \cL_s^{\mathrm{exp}}\phi(w)=R\bigl(K_s\phi(w)-\phi(w)\bigr),
 \qquad
 \norm{\cL_s^{\mathrm{exp}}\phi}_\infty\le2R\norm{\phi}_\infty.
\]
Posterior invariance gives
\begin{equation}\label{mh:invariant}
 p_s[\cL_s^{\mathrm{exp}}\phi]=0.
\end{equation}
Consequently, the law $\mu_t$ of a solution satisfies, between observed
events and for almost every $t$,
\[
 \frac{\d}{\d t}\mu_t[\phi]
 =\mu_t[\Lambda_t]\mu_t[\phi]-\mu_t[\phi\Lambda_t]
       +\mu_t[\cL_t^{\mathrm{exp}}\phi].
\]
The posterior solves the same equation by~\eqref{mh:invariant}, and the
observation update remains $\mu_\tau=r^i_\tau(\mu_{\tau-})$.
For $\varepsilon_t=\mu_t-p_t$, the only new term in the uniqueness
estimate is bounded by $2R\norm{\varepsilon_t}_{\mathrm{TV}}$.
On an interval without an observed event after $t_0$, this gives
\[
 \norm{\varepsilon_t}_{\mathrm{TV}}
 \le\norm{\varepsilon_{t_0}}_{\mathrm{TV}}
 +(3\overline\Lambda+2R)\int_{t_0}^t
                  \norm{\varepsilon_s}_{\mathrm{TV}}\,\d s.
\]
Gr\"onwall's lemma and the unchanged observation updates give
$\mu_t=p_t$ throughout $[0,T]$.

For existence, freeze the resampling laws at $p_{s-}$ and $p_\tau$,
and use the explicit sampler $h_s$ given above.
Finally, although the samplers in the coupling depend on the joint
particle past, each comparison coordinate has resampling law $p_{s-}$
and exploration transition $K_s(\bar w^l_{s-},\cdot)$ conditionally on
that past. Independent clocks across labels therefore give the joint
generator equal to the sum of the one-particle generators. At each
observed event, the independent uniform marks give the product reset
law $p_\tau^{\otimes L}$. These bounded-rate transition rules and the
initial law $p_0^{\otimes L}$ uniquely determine the joint law, which is
that of independent mean-field copies. This proves the last assertion.
\end{proof}

\begin{proof}[Proof of Theorem~\ref{mh:convergence}]
We use the coupling constructed above and set
$e_t=\E'[\norm{w_t^l-\bar w_t^l}_1]$, which does not depend on $l$
by exchangeability. By Proposition~\ref{mh:meanfield}, the comparison
particles are independent with law $p_t$. The sampling estimates
\eqref{eq:meanfield-test-bound} and~\eqref{eq:wasserstein-coupling-bound},
as well as~\eqref{eq:coupled-test-bound}, hold unchanged.
All the resampling contributions to $e_t$ are estimated exactly as in
the proof of Theorem~\ref{thm:particle-convergence}.
The only additional contribution comes from the common exploration
clock. By predictability, the intensity $R\,\d s\,\d u$, and the optimal
coupling identity~\eqref{mh:exploration-coupling}, it is
\begin{align*}
 I_t^K
 &:=\E'\!\int_{(0,t]\times[0,1]}
   \left(\norm{h_s^{l,L}(u)-\bar h_s^l(u)}_1
           -\norm{w^l_{s-}-\bar w^l_{s-}}_1\right)
       \cM^l(\d s,\d u)\\
 &=R\int_0^t\E'\!\left[
       W_1\bigl(K_s(w^l_{s-},\cdot),K_s(\bar w^l_{s-},\cdot)\bigr)
       -\norm{w^l_{s-}-\bar w^l_{s-}}_1\right]\,\d s\\
 &\le R\int_0^t(\kappa_s-1)e_s\,\d s
 \le R\int_0^t(\kappa_s-1)_+e_s\,\d s.
\end{align*}
We used~\eqref{mh:kernel-lipschitz}; left limits can be replaced by
current values in the Lebesgue integrals. In particular, exploration
adds no sampling-error term: only the coefficient multiplying $e_s$
changes. With $A_t,B_t,C_s^i$ as in the proof without exploration,
the same estimates therefore give
\[
 \begin{split}
 e_t\le{}&\int_0^t
   \bigl(2\overline\Lambda+D_{\cW}\ell_s+R(\kappa_s-1)_+\bigr)
       e_s\,\d s\\
 &+\sum_{i=1}^p\sum_{\tau_k^i\le t}
       (C_{\tau_k^i}^i+1)e_{\tau_k^i-}+B_t\rho_d(L).
 \end{split}
\]
The same Gr\"onwall argument between observations and iteration at
observed events yield
\begin{equation}\label{mh:coupling-closure}
 e_t\le B_t\exp\left(A_t+R\int_0^t(\kappa_s-1)_+\,\d s\right)
             \rho_d(L)=C_t^K\rho_d(L).
\end{equation}
Combining this with~\eqref{eq:meanfield-test-bound}
and~\eqref{eq:coupled-test-bound} proves~\eqref{mh:convergence-bound}.
The joint coupling of the first $k$ particles has expected total
distance at most $ke_t$ from $k$ independent draws from $p_t$.
Conditional propagation of chaos and convergence in probability,
followed by convergence in probability jointly over the data and
particle randomness, now follow exactly as in
Theorem~\ref{thm:particle-convergence}.
\end{proof}

\section{Numerical experiments}
\label{sec:numerics}

We evaluate the particle algorithm of Definition~\ref{def:particle-system},
with and without the Metropolis--Hastings (MH) mutation of
Section~\ref{mh:algorithm}, on the neuronal network PDMP of
Definition~\ref{def:neurons}. We write $n$ for the number of neurons and
$p$ for the connection probability. We set $W_{ii}=0$ almost surely and
draw the $n(n-1)$ directed weights $W_{ji}$, $j\ne i$, independently from
a Bernoulli$(p)$ distribution with $p=0.3$. A spike of neuron $j$ resets
its voltage to zero and adds $W_{ji}$ to the voltage of each other neuron
$i$. We take $a=1$ and $f(v)=0.05+(1+e^{-v})^{-1}$. For the comparison
with the reference posterior below, we start all voltages at zero.

\subsection{Reference posterior and particle approximations}

Let $w^i=(w_{ji})_{j\ne i}$ denote the incoming weights of neuron $i$.
Given the observed spike trains, its voltage depends only on $w^i$ through
the spikes received since its last reset, as in~\eqref{eq:neuron-reconstruction}.
The likelihood therefore factorizes by receiving neuron. With our independent
prior, the posterior also factorizes as $p_t(w)=\prod_{i=1}^n p_t^i(w^i)$.
For each of the $2^{n-1}$ possible incoming vectors, we evaluate the
likelihood factor of neuron $i$ in~\eqref{eq:likelihood}, using quadrature
for the integrated firing rate. Multiplying by the Bernoulli prior and
normalizing over these vectors gives a reference posterior $p_t^i$ for
assessing particle error.

We compare two particle approximations of $p_t^1$. In the first, each
particle carries a whole matrix. At every network spike, resampling copies
all its columns from one parent. In the second, each particle carries only
the incoming vector of neuron~1. This filter reconstructs neuron~1's
voltage from the same recording and resamples when neuron~1 spikes.
In either filter, an MH proposal flips one uniformly chosen free weight.
Only the likelihood factor for the receiving neuron changes, so the
acceptance probability in~\eqref{mh:acceptance} uses that neuron's
likelihood ratio and the Bernoulli prior odds for the proposed flip.

\subsection{Effect of mutation}

We simulate three independent networks and spike recordings of length $T=50$
for each of $n=6$ and $n=8$, corresponding to 30 and 56 unknown weights.
For each recording and particle count $L$, we run each of the four methods
twice. In the runs with mutation, each matrix particle proposes flips at
rate $0.5n$ and each vector particle at rate $0.5$. Thus a particular
free weight is proposed at the same rate $0.5/(n-1)$ in both algorithms.
Let $\widehat p_T^{1,L}$ be the empirical distribution of neuron~1's
incoming vector in the population of $L$ particles. We measure its error
by the total variation (TV) distance
\begin{equation}\label{eq:num-tv}
 e_{T,1}^L=\frac12\sum_{u\in\{0,1\}^{n-1}}
 \left|\widehat p_T^{1,L}(u)-p_T^1(u)\right|.
\end{equation}

\begin{figure}[!htbp]
 \centering
 \includegraphics[width=\linewidth]{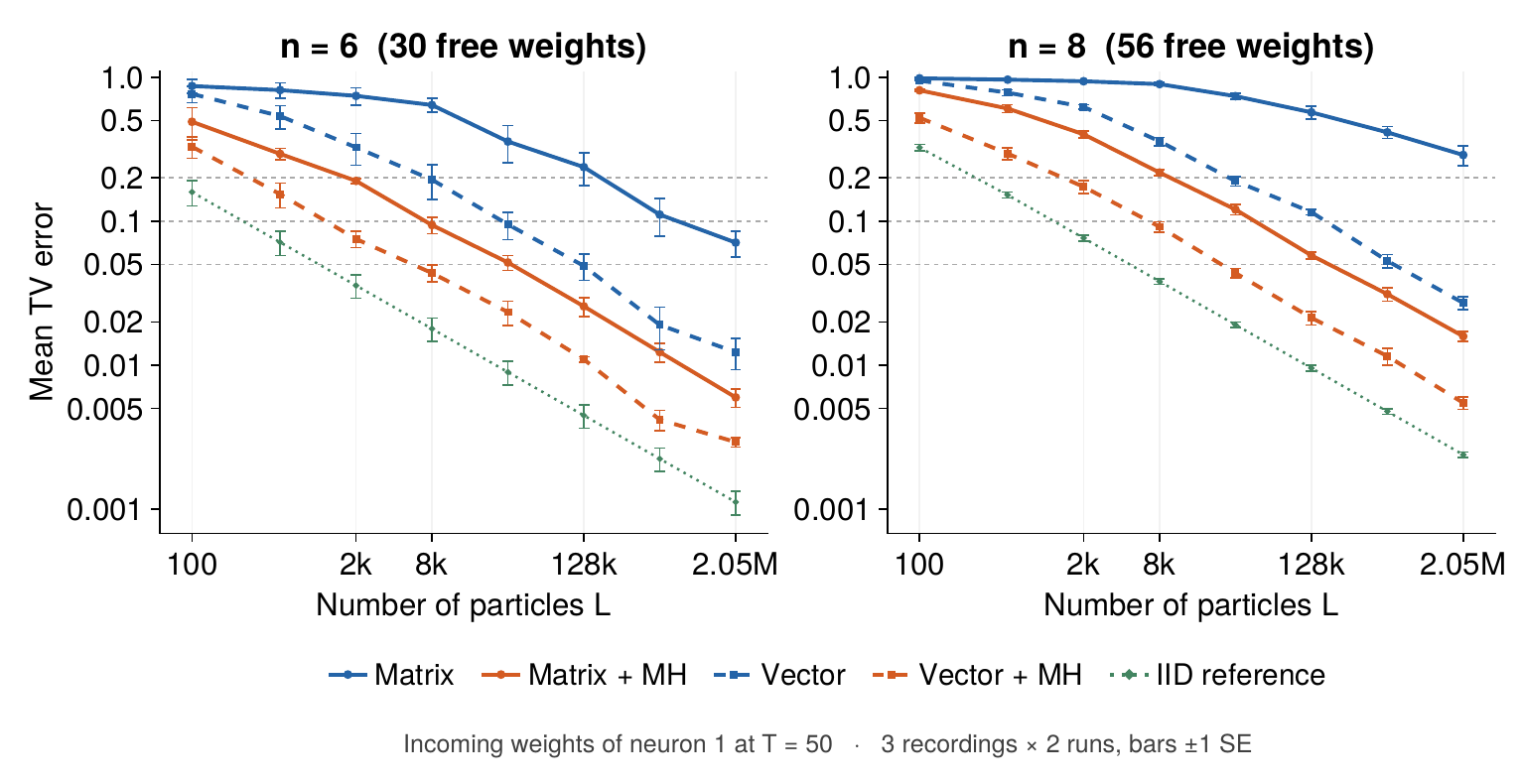}
 \caption{Mean total variation error for the posterior of neuron~1's
 incoming weights at $T=50$. Solid and dashed curves correspond to matrix
 and vector particles, respectively. We average the two runs on each recording.
 Error bars show one standard error across the three recording means.
 The IID reference gives the expected error of a histogram formed from
 $L$ independent draws from the reference posterior.}
 \label{fig:num-matrix-errors}
\end{figure}

Figure~\ref{fig:num-matrix-errors} shows that MH reduces the mean error
for both particle representations. At $L=2\,048\,000$, adding MH to the
whole-matrix filter reduces mean TV from $0.071$ to $0.0060$ for $n=6$
and from $0.289$ to $0.0159$ for $n=8$. Copying and resampling can
eliminate an incoming vector from the population. MH can reintroduce it
through a sequence of accepted flips.

With MH, whole-matrix particles first attain mean TV below $0.05$ on
the tested grid at $L=128\,000$ for $n=6$ and $L=512\,000$ for $n=8$.
The single-vector filter reaches the same threshold with MH at $8\,000$
and $32\,000$ particles, respectively.

\FloatBarrier
\subsection{Reconstructing an eight-neuron network}\label{sec:num-reconstruction}

We now infer both the connections between eight neurons and their
individual firing scales from the times and neuron labels of
$22\,727$ spikes (simulated data) recorded on $[0,4000]$. We use the zero-diagonal
Bernoulli$(0.3)$ connectivity prior. Each neuron $i$ has an unknown,
time-independent firing scale $\Lambda_i$ and intensity
$\lambda_t^i=\Lambda_i f(V^i_{t-})$. Thus neurons at the same voltage
can fire at different rates. At zero voltage the rate is $0.55\Lambda_i$.
The scales have independent Gamma priors with shape $2$ and rate $2$,
independent of $W$.

The initial voltages $V_0$ are also unknown. To allow the network to
approach stationarity before recording begins, we set all voltages to
zero at time $-50$ and simulate the network up to time $0$. For fixed
$\theta=(W,\Lambda)$, the law of $V_0$ after this warm-up defines our
conditional prior $\mu_\theta$. It depends on both the firing scales,
which affect the spike rates, and the connections, which determine the
voltage increments. Each $V_0^i$ affects neuron $i$'s intensity only
until its first recorded spike resets its voltage. For a study of
invariant laws in a related model with zero firing rate at zero voltage,
see \citet{DuarteOst}.

Each of the $20\,000$ particles carries $(\theta,V_0)$. We use the
continuous-time copying and spike resampling rules of
Definition~\ref{def:particle-system}. In this experiment, we schedule
MH sweeps at fixed times $t=k/(nR)=k/8$ for $R=1$ and $k\geq1$.
At each sweep, the particles independently choose between two equally
likely proposals. Each particle flips a uniformly chosen off-diagonal
weight or changes a uniformly
chosen firing scale from $u$ to $u'=u\exp(0.25Z)$, $Z\sim\mathcal N(0,1)$.
In either case it draws a fresh initial voltage vector $v'$ from
$\mu_{\theta'}$ by simulating under the proposed parameters. Writing
$L_t(\theta,v)$ for the likelihood~\eqref{eq:likelihood} of the full
recording through time $t$, the acceptance probability is
\[
 \min\!\left\{1,\frac{L_t(\theta',v')}{L_t(\theta,v)}\,C\right\},
 \qquad C=
 \begin{cases}
 p/(1-p) & \text{for adding an edge},\\
 (1-p)/p & \text{for removing an edge},\\
 (u'/u)^2\exp[-2(u'-u)] & \text{for changing a firing scale}.
 \end{cases}
\]
Drawing $v'$ from its conditional prior makes the warm-up laws cancel in
the MH ratio. For a scale change, $C$ combines the Gamma prior ratio
with the Hastings correction $u'/u$. On rejection the entire particle
retains its previous state.

\begin{figure}[!htbp]
 \centering
 \includegraphics[width=.329\linewidth]{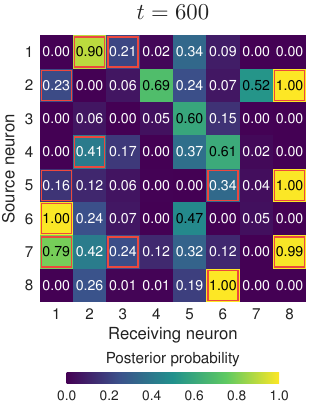}\hfill
 \includegraphics[width=.329\linewidth]{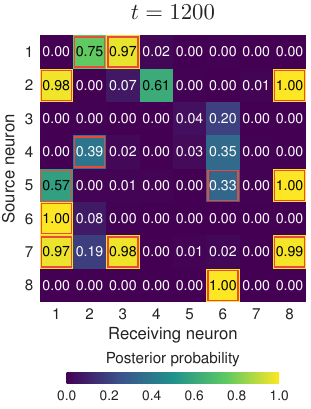}\hfill
 \includegraphics[width=.329\linewidth]{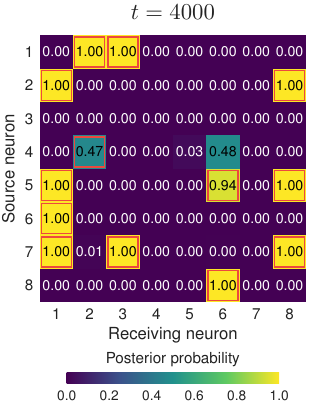}
 \caption{Reconstruction of the same eight-neuron network at three
 observation times. Each cell gives the fraction of particles containing
 the connection from the row neuron to the column neuron, rounded to two
 decimals. Red outlines mark the connections in the generating network.}
 \label{fig:num-reconstruction}
\end{figure}
\FloatBarrier

Figure~\ref{fig:num-reconstruction} shows how the estimated posterior
probability of each directed connection changes as more spikes are observed.
We declare a connection present if its probability exceeds $0.5$.
At $t=600$, $1200$ and $4000$, this rule recovers $7$, $11$ and $12$ of
the $13$ true connections, with $4$, $1$ and $0$ false positives, respectively.
At $t=4000$, the missed connection $4\to2$ has probability $0.465$,
close to the $0.477$ assigned to the absent connection $4\to6$.

Table~\ref{tab:num-firing-scales} gives the firing-scale estimates at
the same three times. At $t=4000$ the central $95\%$ credible interval
contains the generating value for each neuron.

The accompanying JavaScript interface\footnote{\url{https://quentincormier.org/simulations/spikes-and-connections.html}}
lets readers simulate a network, run the particle algorithm and compare
the inferred connections with the true ones.

\begin{table}[!htbp]
 \centering
 \caption{Firing scales in the eight-neuron network. Each time column gives
 the posterior mean followed by the central $95\%$ credible interval in
 brackets.}
 \label{tab:num-firing-scales}
 \small
 \begin{tabular*}{\linewidth}{@{\extracolsep{\fill}}crccc@{}}
  \toprule
  Neuron $i$ & True $\Lambda_i$ & $t=600$ & $t=1200$ & $t=4000$ \\
  \midrule
  1 & 1.399 & $1.603\;[1.461,1.773]$ & $1.465\;[1.381,1.561]$ & $1.422\;[1.381,1.470]$ \\
  2 & 0.473 & $0.437\;[0.340,0.533]$ & $0.520\;[0.424,0.705]$ & $0.487\;[0.454,0.519]$ \\
  3 & 0.732 & $0.856\;[0.649,1.034]$ & $0.710\;[0.647,0.805]$ & $0.735\;[0.705,0.767]$ \\
  4 & 0.674 & $0.617\;[0.489,0.753]$ & $0.619\;[0.533,0.702]$ & $0.662\;[0.633,0.699]$ \\
  5 & 0.601 & $0.404\;[0.301,0.552]$ & $0.592\;[0.507,0.651]$ & $0.604\;[0.555,0.639]$ \\
  6 & 0.821 & $0.819\;[0.709,0.905]$ & $0.805\;[0.737,0.890]$ & $0.818\;[0.784,0.860]$ \\
  7 & 0.832 & $0.784\;[0.648,0.919]$ & $0.831\;[0.763,0.904]$ & $0.838\;[0.800,0.874]$ \\
  8 & 3.204 & $3.105\;[2.920,3.266]$ & $3.156\;[3.026,3.301]$ & $3.171\;[3.111,3.244]$ \\
  \bottomrule
 \end{tabular*}
\end{table}
\FloatBarrier

\appendix
\section{Measurable sampling maps and optimal couplings}
\label{app:measurable-sampling}
This appendix justifies the sampling maps used in
Section~\ref{sec:meanfield} and the coupling in
Section~\ref{sec:coupling-construction}. All spaces of probability measures
carry the Borel $\sigma$-field of weak convergence. We give constructions
that are jointly measurable in the measures being sampled and in the
uniform variable, then compose them with the pre-jump laws.

\begin{lemma}[A jointly measurable sampler]\label{app:lem-sampler}
For every nonempty compact metric space $E$, there is a Borel map
\[
 \mathsf S_E:\cP(E)\times[0,1]\longrightarrow E
\]
such that, for every $\nu\in\cP(E)$,
\begin{equation}\label{app:eq-sampler}
 \bigl(\mathsf S_E(\nu,\cdot)\bigr)_\#\cU_{[0,1]}=\nu.
\end{equation}
\end{lemma}
This is a special case of the kernel representation lemma
\cite[Lemma~4.22, p.~94]{bib:kallenberg}, applied to the probability
kernel $(\nu,A)\mapsto\nu(A)$ from $\cP(E)$ to $E$. We give a constructive
proof in the compact setting for completeness.
\begin{proof}
Choose finite Borel partitions
$(C_{n,j})_{1\le j\le m_n}$ of $E$ into nonempty cells of diameter at
most $2^{-n}$, each partition refining the previous one. Such partitions
are obtained from finite covers by sufficiently small balls and successive
refinement. Order the cells so that the children of each parent occur
consecutively, in the order of the parent cells. Fix $x_0\in E$ and
representatives $x_{n,j}\in C_{n,j}$, and define
\[
 a_{n,0}(\nu)=0,\qquad
 a_{n,j}(\nu)=\sum_{k=1}^j\nu(C_{n,k}).
\]
For $0\le u<1$, set $X_n(\nu,u)=x_{n,j}$ when
$a_{n,j-1}(\nu)\le u<a_{n,j}(\nu)$, and set $X_n(\nu,1)=x_0$.
Cells of zero mass correspond to
empty intervals. For every Borel set $A\subset E$, the evaluation
$\nu\mapsto\nu(A)$ is Borel measurable: this holds for open sets by
lower semicontinuity and extends to Borel sets by a monotone-class
argument. Hence each $X_n$ is jointly Borel measurable.

The chosen ordering makes the intervals at level $n+1$ subdivide those
at level $n$. Thus the cells selected by a fixed $(\nu,u)$ are nested,
and $d_E(X_n(\nu,u),X_m(\nu,u))\le2^{-n}$ whenever $m\ge n$.
Define $\mathsf S_E(\nu,u)=\lim_nX_n(\nu,u)$ for $u<1$, and set
$\mathsf S_E(\nu,1)=x_0$. Compactness guarantees
the limit, and this pointwise limit of Borel maps is Borel measurable.

For every continuous $\phi:E\to\R$,
\[
 \int_0^1\phi(X_n(\nu,u))\,\d u
 =\sum_{j=1}^{m_n}\nu(C_{n,j})\phi(x_{n,j})
 \longrightarrow\nu[\phi]
\]
by uniform continuity. Dominated convergence identifies this limit with
the expectation of $\phi(\mathsf S_E(\nu,U))$ for a uniform $U$.
Since continuous functions determine probability measures on $E$, this
proves~\eqref{app:eq-sampler}.
\end{proof}

\begin{lemma}[A measurable choice of optimal coupling]
\label{app:lem-optimal-selector}
There is a Borel map
\[
 \mathsf K:\cP(\cW)\times\cP(\cW)\longrightarrow\cP(\cW^2)
\]
such that $\mathsf K(\mu,\nu)$ has marginals $\mu,\nu$ and
\begin{equation}\label{app:eq-optimal-selector}
 \int_{\cW^2}\norm{x-y}_1\,\mathsf K(\mu,\nu)(\d x,\d y)
 =W_1(\mu,\nu)
\end{equation}
for every pair $(\mu,\nu)$.
\end{lemma}
This follows from the measurable selection of optimal plans in
\cite[Corollary~5.22]{bib:villani}, with parameter space
$\cP(\cW)^2$ and continuous cost $c(x,y)=\norm{x-y}_1$.

Combining the two lemmas gives a jointly Borel map
\begin{equation}\label{app:eq-coupled-sampler}
 \mathsf H(\mu,\nu,u)
 :=\mathsf S_{\cW^2}\bigl(\mathsf K(\mu,\nu),u\bigr)
 =\bigl(\mathsf H_1(\mu,\nu,u),\mathsf H_2(\mu,\nu,u)\bigr).
\end{equation}
For every $(\mu,\nu)$, its pushforward of the uniform law is an optimal
coupling. In particular, it samples both marginals using the same uniform
variable and realizes their $W_1$ distance exactly.

\begin{proposition}[Predictable sampling maps]
\label{app:prop-predictable-samplers}
Let $\alpha_s,\beta_s$ be predictable $\cP(\cW)$-valued processes on
the particle probability space. Then the maps
\begin{equation}\label{app:eq-predictable-samplers}
 \begin{split}
 h_s(\omega,u)&=\mathsf S_{\cW}(\alpha_s(\omega),u),\\
 \bigl(h_s^1(\omega,u),h_s^2(\omega,u)\bigr)
 &=\mathsf H(\alpha_s(\omega),\beta_s(\omega),u)
 \end{split}
\end{equation}
are $\mathcal P_{\mathrm{pred}}\otimes\mathcal B([0,1])$-measurable.
The map $h_s$ samples $\alpha_s$, while $(h_s^1,h_s^2)$ samples an optimal
coupling of $(\alpha_s,\beta_s)$. At an observed event $\tau$, the same
constructions applied to $\cG_{\tau-}$-measurable random measures are
$\cG_{\tau-}\otimes\mathcal B([0,1])$-measurable.
\end{proposition}
\begin{proof}
The asserted joint measurability follows by composition with the Borel
maps $\mathsf S_{\cW}$ and $\mathsf H$. The sampling and cost identities
hold for every input measure by the preceding lemmas, hence also after
substitution of the random measures, pathwise. The same composition
argument applies with the $\sigma$-field $\cG_{\tau-}$ at an observed event.
\end{proof}

We now apply the proposition to the processes in the paper.
For the standalone McKean--Vlasov equation one may take
\[
 f_s(\omega,u)=\mathsf S_{\cW}(\mu_{s-},u).
\]
For the coupling, take instead
\begin{equation}\label{app:eq-particle-samplers}
 \bigl(f_s^L(\omega,u),f_s(\omega,u)\bigr)
 =\mathsf H(p^L_{s-}(\omega),p_{s-},u).
\end{equation}
These maps have the stated joint predictability and, by
\eqref{app:eq-coupled-sampler}, sample the prescribed marginals and
realize their $W_1$ distance. The map $f_s$ in this coupled realization can depend on the
interacting system through $p^L_{s-}$, while still having the prescribed
conditional sampling law $p_{s-}$.

At an observed event $\tau=\tau_k^i$, the observed path is fixed, so both
$\tau$ and its type $i$ are deterministic in this conditional construction.
The map $r_\tau^i:\cP(\cW)\to\cP(\cW)$ is continuous for weak
convergence: for every continuous $\phi$, its evaluation is
\[
 r_\tau^i(\nu)[\phi]
 =\frac{\nu[\phi\lambda_\tau^i]}{\nu[\lambda_\tau^i]},
\]
where $\lambda_\tau^i$ is continuous and bounded on $\cW$ and the
denominator is at least $\underline\lambda>0$. Hence the transformed
pre-event measures are $\cG_{\tau-}$-measurable. We may therefore take
\begin{align*}
 f_\tau^i(\omega,u)
 &=\mathsf S_{\cW}\bigl(r_\tau^i(\mu_{\tau-}),u\bigr)
 &&\text{for the standalone process},\\
 \bigl(f_\tau^{i,L}(\omega,u),f_\tau^i(\omega,u)\bigr)
 &=\mathsf H\bigl(r_\tau^i(p^L_{\tau-}(\omega)),
                 r_\tau^i(p_{\tau-}),u\bigr)
 &&\text{for the coupling}.
\end{align*}
Both choices are $\cG_{\tau-}\otimes\mathcal B([0,1])$-measurable.
For each type $i$, extend these maps to all other times by an arbitrary
fixed point of $\cW$ (in each coordinate for a pair of maps). Since the
observed times are deterministic and finite in number, their graphs are
predictable sets, and the pre-event measurability makes these extensions
$\mathcal P_{\mathrm{pred}}\otimes\mathcal B([0,1])$-measurable.
This gives the event samplers required in
Definition~\ref{def:meanfield-solution} and in the $\cQ^l$ integrals
of~\eqref{eq:coupled-particles}.

\section{A martingale strong law}
\label{app:martingale-strong-law}
The following strong law is a consequence of Doob's maximal inequality
and the first Borel--Cantelli lemma; see
\cite[Theorems~9.16(i) and~4.18]{bib:kallenberg}.
The extension of the maximal inequality to c\`adl\`ag processes is
explicitly discussed in \cite[p.~202]{bib:kallenberg}. 
\begin{lemma}[Martingale strong law]
\label{con:lem-martingale}
Let $(M_t)_{t\ge0}$ be a real-valued, c\`adl\`ag square-integrable martingale
with $M_0=0$. Suppose there is a deterministic constant $C<\infty$ such
that $\E[M_t^2]\le Ct$ for every $t\ge0$. Then $M_t/t\to0$ almost surely
as $t\to\infty$.\end{lemma}
\subsubsection*{AI declaration}AI tools were used to proofreading the manuscript and to assist in simplifying
and refining the presentation of some proofs, in particular in the Appendix. The authors assume full
responsibility for the mathematical content and the references.
\bibliographystyle{abbrvnat}
\bibliography{biblio}
\end{document}